\ifdefined\pdfoutput\pdfoutput=1\fi
\documentclass[11pt,reqno,a4paper]{amsart}
\usepackage[T1]{fontenc}
\usepackage{lmodern}
\usepackage{amsmath,amssymb,array,booktabs,longtable}
\usepackage[margin=25mm]{geometry}
\usepackage[expansion=false]{microtype}
\usepackage[hidelinks,bookmarksnumbered]{hyperref}
\hypersetup{pdftitle={Identity bases for five-element semirings with zero},pdfauthor={Aifa Wang},pdfsubject={Identity bases of finite semirings}}
\newtheorem{thm}{Theorem}[section]
\newtheorem{lem}[thm]{Lemma}
\newtheorem{prop}[thm]{Proposition}
\newtheorem{cor}[thm]{Corollary}
\theoremstyle{definition}
\newtheorem{ex}[thm]{Example}
\newcommand{\supp}{\operatorname{supp}}
\newcommand{\Var}{\operatorname{Var}}

\newcommand{\Zt}[1]{Z_{#1}}
\newcommand{\FF}{\mathbb F_2}
\newcommand{\Fin}{\mathrm{FB}}
\newcommand{\NFin}{\mathrm{NFB}}
\newcommand{\ab}{\mathrel{\preccurlyeq}}

\newcommand{\eqn}[1]{\textup{(\ref{#1})}}
\hypersetup{bookmarksdepth=2}
\numberwithin{equation}{section}
\title[Identity bases for five-element semirings with zero]{Identity bases for five-element semirings with zero}
\author{Aifa Wang}
\date{}
\subjclass[2020]{Primary 16Y60, 08B05. Secondary 20M07}
\keywords{Finite semiring, absorbing zero, identity basis, semiring variety}
\begin{document}
\begin{abstract}
Of the 4,717 five-element semirings with zero, 4,583 are finitely based and 134 are nonfinitely based, in the binary signature and with zero named. Earlier classifications leave 2,719 types with nonidempotent addition and no multiplicative identity. Exactly 25 of these are nonfinitely based. Among all 134 negative cases, precisely three have a finitely based subsemiring of additive idempotents. For two opposite examples, the directed \(n\)-cycle identity follows from identities in at most \(k\) variables exactly when \(k\ge n\), for every \(n\ge5\).

\end{abstract}
\maketitle
\raggedbottom
\section{Introduction}
A semiring with zero has a commutative additive monoid \((A,+,0)\), an associative multiplication distributive on both sides, and \(0a=a0=0\). A multiplicative identity is optional. We call \(A\) \emph{finitely based} (FB) if its identities follow from finitely many of them, and NFB otherwise. Write \(\Var(A)\) for its generated variety. We count up to isomorphism, distinguishing opposite semirings when they are nonisomorphic.

\begin{thm}\label{th:main}
The basis classification of five-element semirings with zero, up to isomorphism, is as follows. It holds in both signatures $(+,\cdot,0)$ and $(+,\cdot)$.
\[
\begin{array}{llrrr}
\toprule
\text{Addition}&\text{Multiplicative identity}&\Fin&\NFin&\text{Total}\\
\midrule
\text{idempotent}&\text{present}&118&31&149\\
\text{idempotent}&\text{absent}&1630&73&1703\\
\text{nonidempotent}&\text{present}&141&5&146\\
\text{nonidempotent}&\text{absent}&2694&25&2719\\
\midrule
&&4583&134&4717\\
\bottomrule
\end{array}
\]
Appendix~\ref{app:negative} lists all 134 negative indices. Appendix~\ref{app:register} gives the operations and proof for each index.
\end{thm}
Edwards, Mitchell and Ragavan count 4,717 types with zero. Of these, 1,852 have idempotent addition, 295 have a unit, and 149 have both properties \cite[Tables~1 and~3]{EMR}. The first class is covered by \cite[Theorem~1.1 and Appendices~A, C]{FiveAI} and the second by \cite[Theorem~1.1 and Appendix~B]{Unital}. Their union accounts for 1,998 entries. In the remaining 2,719, setting variables to zero isolates the terms supported on a prescribed set. Their multiplicities matter in both the positive arguments and the cycle obstruction.

Anchored odd cycles were used in \cite[Proposition~6.2]{Anchored}, and \cite[Theorem~3.4]{Unital} gives a variable bound for undirected cycles in a commutative unital example. In Theorem~\ref{th:cycle} the orientation fixes a summand from either endpoint. Corollary~\ref{co:images} identifies all three algebras with a finitely based idempotent image that are themselves NFB, and Corollary~\ref{co:extensions} counts the changes of basis status under external adjunction of a zero.

\section{Zero, support, and bounded sums}\label{sec:tools}

A word is a nonempty string of variables. A literal has length one. A letter is simple if it occurs once. After distribution a term is a multiset of words, with \(0\) the empty sum. Write \(\supp(w)\) for the letters of \(w\), \(P|_S\) for the occurrences in \(P\) supported inside \(S\), and \(P_S\) for those supported on exactly \(S\). Substituting zero outside \(S\) gives \(P|_S\). For an additive idempotent term \(e\), the notation \(e\ab P\) means \(P+e=P\). On idempotents this gives the join order. Substitutions may be arbitrary terms. A missing word factor in a formula is simply omitted.

\begin{lem}\label{le:zero}
Naming the zero of a semiring with zero preserves and reflects finite basability.
\end{lem}
\begin{proof}
Extend a binary basis by the zero axioms and simplify every occurrence of zero. The only additional nontrivial case is \(p=0\) with \(p\) binary. Then \(p+y=y\) is a valid binary identity for fresh \(y\), and setting \(y=0\) gives \(p=0\).

Conversely, let \(\Sigma\) be a finite basis with zero, including the semiring axioms. If a binary term is identically zero, identify its variables to obtain a unary zero term \(r(x)\). Replace \(0\) throughout \(\Sigma\) by \(r(z)\), with \(z\) fresh, and adjoin \(r(x)=r(y)\). In any binary model the common value names a zero and gives an expansion satisfying \(\Sigma\).

Otherwise, specialize any subset of variables in each axiom to zero, simplify, and keep the equations with two binary sides, together with the binary semiring axioms. There are finitely many. In a deduction simplify at every step. In the axiom being used, first specialize the variables whose images simplify to zero. A specialization cannot have exactly one binary side, for that side would be an identically zero term. Two zero sides give the same value in the context. With two binary sides the simplified context either erases the occurrence or gives a binary context. This simulates every step between binary endpoints.

\end{proof}

\begin{lem}\label{le:rank}
For a finite algebra of finite type and any fixed \(k\ge1\), a finite set of valid identities implies every valid identity in at most \(k\) variables.
\end{lem}
\begin{proof}
In the algebra of \(k\)-ary term functions choose a term for each function. List the value of each basic operation on representatives as an equation with its representative, and identify the variables and constants with theirs. Structural induction reduces each term to its representative.
\end{proof}

In a valid equation \(P=Q\), replace exact-support blocks in order of increasing cardinality. When \(S\) is reached, all proper-support blocks inside \(S\) agree. Restriction gives
\begin{equation}\label{eq:block}
          D+P_S=D+Q_S,\qquad D=\sum_{T\subsetneq S}Q_T .
\end{equation}
Place its deduction beside the terms whose support meets the complement of \(S\). This replaces the \(S\)-block and preserves every other occurrence.

If every product of length \(d\) is zero, the law \(x_1\cdots x_d=0\) leaves only words on at most \(d-1\) variables. Lemma~\ref{le:rank} supplies every restricted equation at this rank, so the support induction gives a finite basis. There are \(78,162,21,1\) examples of exact nilpotency indices \(2,3,4,5\), respectively. At index two only literals survive. Let \(i,p\) be the index and period of the sequence of unary functions \(x\mapsto nx\), starting at \(n=0\). Setting every other variable equal to zero detects equality of the coefficient functions. Thus \((i+p)x=ix\) and \(xy=0\) suffice relative to the semiring axioms.

\begin{ex}\label{ex:weights}
The unique example of multiplicative nilpotency index five, \(Z_{3831}\), has a short basis. Give the four nonzero elements weights \(1,2,3,4\), giving zero weight \(\infty\). Addition takes the smaller weight. Multiplication adds weights, sending a sum exceeding 4 to \(\infty\). Relative to the semiring axioms take
\[
\begin{gathered}
 x+x=x,\qquad xy=yx,\qquad x_1x_2x_3x_4x_5=0,\\
 xy\ab x,\qquad xy\ab x^2+y^3,\qquad xyz\ab x^2y+xy^2 .
\end{gathered}
\]
\end{ex}
\begin{proof}
For positive weights \(a,b\) with \(a+b\le4\), either \(a\le b\) or \(2b\le a\), so \(\min(2a,3b)\le a+b\). For \(a+b+c\le4\) one has \(\min(a,b)\le c\), which proves the last law. The other laws follow from the operations.

It suffices to derive every valid absorption \(w\ab P\) with \(w\) a monomial of degree at most four. Put the letters outside \(S=\supp(w)\) equal to zero, and discard words of degree at least five. A derivation from the remaining summands is still valid beside the discarded ones. Giving weight one to every letter of \(S\) shows that \(P\) contains some monomial of degree at most \(\deg w\). If a member of \(P\) divides \(w\), the law \(xy\ab x\) proves the absorption. Henceforth exclude such divisors.

First let \(\deg w=4\). For a monomial \(M\) of degree two the fifth law gives
\[
                 Mxy\ab Mx^2+My^3=Mx^2 .
\]
Thus one factor of a quartic may be replaced by a second copy of any other factor still present. Given \(v\in P\), multiply \(v\) to degree four by repeating one of its letters. Every letter needed in this quartic occurs in \(w\). Whenever an exponent is too large, transfer one copy to a letter whose exponent is too small. Each transfer is the displayed absorption, and each step reduces the total excess by one. Dropping the factors appended to \(v\) gives \(w\ab v\). We shall use this quartic case also for smaller targets.

For a pure power the all-one assignment has already supplied a divisor. For \(w=xy\) the summand of degree at most two must therefore be \(x^2\) or \(y^2\), say \(x^2\). At weights \(x=2,\ y=1\) the target has weight three. After divisors have been excluded, the only possible witnesses are \(y^2,y^3\). In either case \(xy\ab x^2+y^3\) suffices.

For \(w=x^2y\), the last law with two letters identified gives \(x^2y\ab x^3\). Also \(x^2y\ab y^2+x^6=y^2\). If neither \(x^3\) nor \(y^2\) occurs, the summand of degree at most three is \(xy^2\) or \(y^3\). At weights \(x=1,\ y=2\) the only remaining witness of weight at most four is \(x^4\). Multiplying \(yx\ab y^2+x^3\) by \(x\) gives \(x^2y\ab xy^2+x^4\). Since \(xy^2\ab y^3\), this proves both cases.

It remains to take \(w=xyz\) with distinct letters. A square \(x^2\in P\) suffices, since \(xyz\ab x^2+(yz)^3=x^2\). With squares and divisors excluded, the all-one assignment supplies \(p=x^2a\), after renaming, for some \(a\in\{x,y,z\}\). Let \(q\in P\) witness the weights \(x=2,\ y=z=1\).
If \(q\) omits \(x\), choose \(b=a\) when \(a\ne x\), and \(b=y\) when \(a=x\). Let \(c\) be the other letter in \(\{y,z\}\). Then
\[
                     xyz\ab bx^2+bc^3\ab p+q .
\]
For the first summand use \(bx^2=p\) or \(bx^2\ab x^3=p\). The quartic \(bc^3\) is absorbed by \(q\) by the quartic case. If \(q\) contains \(x\), its weight is at most four, so it must be \(xy^2\) or \(xz^2\). Rename \(y,z\) so that \(q=xy^2\). For \(a=y\) the last basis law reads \(xyz\ab p+q\). For \(a=x,z\), use \(xyz\ab xy^2+xz^3\) and apply the quartic case to \(xz^3\ab p\). This exhausts the monomials of degrees one through four. In a valid equation each side absorbs every monomial of the other. Adding them in turn gives a derivation through their common sum.
\end{proof}

\begin{lem}\label{le:slots}
Suppose \(A\) is finite and, for some \(m\ge1\), \(bxyc=byxc\) for \(b,c\in A^m\) and \(x,y\in A\). Given \(L\), all valid equations having at most \(L\) word occurrences on either side follow from finitely many valid equations.
\end{lem}
\begin{proof}
Write interchange with \(m\) factors at either end, and include a valid semigroup power law \(x^{r+p}=x^r\), \(r,p\ge1\). In each word reserve its first and last \(m\) positions, or the whole word if they overlap. Interchange permutes the interior. Collect like letters there and reduce each exponent to \(0,\ldots,r+p-1\). Keep all letters appearing at a reserved position anywhere in the equation. There are at most \(4mL\) such letters.

For each other letter record its exponents in the ordered list of all word occurrences on both sides, including zeros. There are at most \(2L\) coordinates. Choose \(s\) with \(A^s=A^t\) for \(t\ge s\), possible since the powers form a descending sequence of finite sets. In a group of \(t>s\) letters with identical lists retain \(s\) representatives. Given their values with ordered product \(u\), take \(t\) values with the same product, using \(A^s=A^t\). At any positive coordinate \(j\), interchange arranges either group in \(j\) copies of its order, with product \(u^j\). At coordinate zero both groups are absent. These choices extend a compressed assignment simultaneously at every coordinate, proving the compressed identity valid.

There are at most \((r+p)^{2L}\) lists, so Lemma~\ref{le:rank} supplies the identity at rank \(4mL+s(r+p)^{2L}\). Partition each original group of size \(t>s\) into \(s\) nonempty lists and substitute their ordered products for the representatives. Each original letter recovers its common exponent at every coordinate. Interchange and the power law restore the original words, including repeated summands. An empty side contributes no coordinates.

\end{proof}

Put \(K=60\) and \(h(x)=Kx\). The additive multiples of an element in a semiring of order at most five become periodic by index five with period dividing \(K\). Consequently \(h(x)+h(x)=h(x)\), \(h^2=h\), and distributivity gives
\[
 h(xy)=h(x)y=xh(y)=h(x)h(y).
\]
The image \(E=h(A)\) is the subsemiring of additive idempotents. Its least element is zero. Every member is the join of the nonzero join-irreducibles below it, by induction in the finite join semilattice.

\begin{lem}\label{le:maps}
Let \(p\) be a unary term inducing an endomorphism and satisfying \(p^2=p\). Then
\[
 \Var(p(A))=\Var(A)\cap\operatorname{Mod}\{p(x)=x\}.
\]
In particular an NFB image under such a term forces \(A\) to be NFB. If \(p,q\) are two such retractions onto FB images and \(x=p(x)+q(x)\), then \(A\) is FB.
\end{lem}
\begin{proof}
The image is a subalgebra satisfying \(p(x)=x\). Each of its identities holds in \(A\) after replacing each variable by its \(p\)-image. In the displayed intersection this recovers the identity itself. For the second assertion about FB images lift each finite basis by the same replacement and include the endomorphism, retraction and decomposition identities. A deduction in an image lifts because a substituted term evaluated at the images is the image of that term. For \(P=Q\) derive equality after \(p\) and after \(q\), then add.
\end{proof}

For a nonempty set \(X\subseteq A\), start at \((\{a\},a)\) for \(a\in X\) and close under
\begin{equation}\label{eq:word}
                (Y,u)\longmapsto(Y\cup\{a\},ua),\qquad a\in X .
\end{equation}
Appending a letter gives this transition, and every transition appends a letter. Induction therefore identifies the states \((X,u)\) with precisely the values of words using all of \(X\), including a product zero. To impose length at least \(d\), start at length \(d\) or record length capped at \(d\). Record distinguished letters separately even when their values agree. First and last letters, or counts capped at two, may be carried along in the same way.

\section{A directed-cycle obstruction}\label{sec:cycle}

Write \(A=Z_{1230}=\{0,b,c,T,d\}\), with \((b,c,T,d)=(3,4,1,2)\) in the catalogue. The two nonzero additive layers are \(\{b,c\}<\{T,d\}\). Within a layer any two elements sum to its idempotent, \(b\) or \(T\). Across layers the higher element is the sum. On nonzero inputs multiplication is given by
\begin{equation}\label{eq:cycleprod}
             cy=y,\qquad xy=h(x)+h(y)\quad(x\ne c),
\end{equation}
where \(h(c)=b\) and \(h(d)=T\). The opposite algebra is \(Z_{1233}\). In a product of nonzero letters the layer is the largest layer present. Its value is \(d\) exactly when the last letter has value \(d\) and all earlier letters have value \(c\). Indeed, a nonfinal factor different from \(c\) gives, on the next multiplication, the idempotent of the largest layer reached. Each subsequent multiplication again gives a layer idempotent by \eqref{eq:cycleprod}.

\begin{thm}\label{th:cycle}
For \(n\ge5\), with cyclic subscripts, put
\[
 P_n=\sum_{i=1}^n x_i x_{i+1},\qquad w_n=x_1\cdots x_n .
\]
The identity \(P_n+h(w_n)=P_n\) holds in \(A\). Every deduction of this identity from identities valid in \(A\) uses an axiom with at least \(n\) distinct variables. This bound is attained. Reversing the words gives the same result for \(A^{\mathrm{op}}\). In particular, both algebras are NFB.
\end{thm}
\begin{proof}
A zero vertex kills \(w_n\). If all vertices are nonzero and low, the edge sum is \(b=h(w_n)\). A high vertex lies on two distinct edges, so the edge sum is \(T=h(w_n)\).

\emph{The edge words.} Suppose \(Q=P_n\) in \(A\). Setting a new letter to \(T\) and all others to \(b\) excludes letters outside the cycle. Setting just one vertex to \(c\) and the others to zero excludes singleton supports. On the endpoints of the edge \(i\to i+1\), assign \(c,c\) and kill the other vertices. The edge sum is \(c\). Exactly one word of \(Q\) survives, since two low words sum to \(b\). Assigning \(c,d\) to these endpoints forces this word to be \(x_i^{m_i}x_{i+1}\), \(m_i\ge1\), by \eqref{eq:cycleprod}.

Suppose an additional occurrence has proper support \(S\). The induced graph on \(S\) consists of directed paths and isolated vertices. If there is an isolated vertex, assign it \(d\), give the other vertices of \(S\) the value \(c\), and set the rest to zero. The extra word is high whereas no edge is high. Otherwise assign \(d\) to the last vertex of one path with the same choices elsewhere. Its incoming edge contributes the unique high term \(d\) in \(P_n\). The corresponding word already contributes \(d\) in \(Q\), and the extra word makes the sum \(T\). Hence every additional occurrence has full support.

\emph{A last-letter test.} Let \(U=V\) hold in \(A\). Suppose \(z\) occurs just once in \(U\), at the end of a summand \(s\). Assign \(z=d\) and give every other letter value \(c\). Since \(U=d\), exactly one summand \(t\) of \(V\) contains \(z\), and \(z\) occurs just once, at its end. For any \(y\ne z\), change only \(y\) to zero. The left side still has value \(d\) exactly when \(y\) is absent from \(s\). The same test on the right gives \(\supp(t)=\supp(s)\).

\emph{The first full-support word.} Read a deduction from \(P_n\) to \(P_n+h(w_n)\). Distribute the one-hole context of each axiom use, replacing one expanded copy at a time. Each change then has the form
\[
 D+L\sigma(U)R\ \longrightarrow\ D+L\sigma(V)R .
\]
Here \(D\) collects the unaffected occurrences, \(\sigma\) is a polynomial substitution, and the word factors \(L,R\) may be absent. Specialize to zero all variables whose images are empty sums and simplify the axiom. A nonempty side at the all-\(c\) assignment has nonzero value, so a surviving change has two nonempty sides. They have the same variables, by assigning \(T\) to one variable and \(b\) to the others. Specialization does not increase the number of variables.

Choose the first change introducing a full-support word. Such a step exists since \(h(w_n)=60w_n\). Before it, the only summands are the single edge words found above. If \(L\) is present, the altered old words start at one vertex and hence belong to its unique outgoing edge. If \(R\) is present, they belong to the unique incoming edge at its last vertex. Every summand of each active variable image occurs as a factor of an altered old word, since all other positions have a nonempty choice. The new words would therefore use at most those two vertices. Thus both exterior factors are absent and \(\sigma(U)\) is a submultiset of the old edge words.

Consider a position of \(z\) in a word of \(U\) of length at least two. Fix all other substitution choices. If the position is first, the last letter of the expansion is fixed. Otherwise its first letter is fixed. Either endpoint specifies the edge uniquely. There is only one occurrence on that edge, so \(\sigma(z)\) has a single summand. Even two choices yielding the same word would give two occurrences. Choices at distinct positions are independent when the same source variable recurs.

If \(\sigma(z)\) has several summands, the preceding argument implies that \(z\) appears in \(U\) only as a literal, once, since two copies would duplicate an edge. Its image consists of whole edge words. The last-letter test applied to \(s=z\) forces the sole corresponding word of \(V\) to be \(z\). Each choice in that word supplies just one edge.

If the single word of \(\sigma(z)\) uses two vertices, it is a factor of an edge word, hence a suffix \(x_i^j x_{i+1}\) with \(j\ge1\). It belongs to this one edge and contains its final vertex once. Thus \(z\) occurs only once in \(U\), at the end of one word \(s\). Every image of a variable preceding \(z\) in \(s\) uses only \(x_i\), since every expansion must be the same edge word. The last-letter test gives the unique word of \(V\) containing \(z\) the same support as \(s\). Its expansions still use only \(x_i,x_{i+1}\).

Neither kind of source variable can occur in the word producing the new full-support summand. Each remaining variable has a single image word on one fixed vertex, no matter how often it occurs. Reaching \(n\) vertices requires \(n\) distinct source variables. The displayed cycle identity itself supplies the matching upper bound. Choosing \(n\) larger than the rank of any proposed finite basis proves nonfinite basability. Word reversal carries both the identity and every deduction to the opposite algebra.
\end{proof}

\section{Retractions, absorption, and group fibres}\label{sec:fibres}

Throughout this section \(A\) has order at most five. A fixed bound on the number of variables gives a finite set of laws by Lemma~\ref{le:rank}. Under interior interchange, a bound on the number of word occurrences suffices by Lemma~\ref{le:slots}.
\begin{prop}\label{pr:cover}
Suppose endomorphic term retractions \(p_i\) have additively idempotent FB images, \(x+p_i(x)=x\), and \(w=\sum_i p_i(w)\) for every \(d\)-fold product \(w\). Then \(A\) is FB. The conclusion also holds when \(E\) is FB, \(A^2\subseteq E\), and \(x+xy=x=x+yx\).
\end{prop}
\begin{proof}
For the first assertion lift the bases of the images by Lemma~\ref{le:maps}. If \(P=Q\) holds in \(A\), then \(p_i(P)=p_i(Q)\) follows from the \(i\)th lifted basis. The law \(x+p_i(x)=x\) therefore allows both sides to acquire the common sum \(H=\sum_i\bigl(p_i(P)+p_i(Q)\bigr)\). A word of length at least \(d\) splits into \(d\) nonempty factors. Replace it by the sum of its projections using the \(d\)-fold product law. Each projected summand already occurs in \(H\) and is idempotent, so the word can be deleted beside \(H\). Every remaining support has fewer than \(d\) letters. At \(S\), each term of \(H|_S\) is an idempotent summand of \(H\). Insert this restriction, apply the bounded-rank equation \(H|_S+D+P_S=H|_S+D+Q_S\), and remove the extra copy of \(H|_S\).

For the second assertion, adjoining any letter on either side of a word gives a product absorbed by the old word. All these products lie in \(E\). Starting at an occurrence of \(x\) and successively adjoining adjacent letters shows that \(x\) absorbs every word of length at least two containing it. First use the valid unary restrictions to align the pure powers of each variable. If a literal occurs on either side, take the side containing that literal as the common representative. Each retained literal then absorbs all longer words containing its variable. The remaining words, apart from the common literals, use none of those variables and have length at least two. Setting the literal variables to zero gives equality of their sums. Since \(A^2\subseteq E\), each of these words equals its \(h\)-image, and the lifted basis of \(E\) proves the equality.
\end{proof}

For a nonempty \(X\subseteq A\setminus\{0\}\) write \(M_X\) for the values of nonempty words over \(X\), and \(V_X(d)\) for the values of words of length at least \(d\) using every element of \(X\). Both include zero when it is attained.

\begin{prop}\label{pr:deep}
Assume the interchange hypothesis of Lemma~\ref{le:slots}. If \(h(v)+a=h(v)\) for \(v\in M_X,\ a\in V_X(d)\) and all \(X\), then \(A\) is FB.
\end{prop}
\begin{proof}
Any \(K|A|\) occurrences with supports contained in \(S\) absorb any sufficiently long word \(w\) of support \(S\). A zero letter in \(S\) kills \(w\). Otherwise \(K\) of the chosen occurrences have a common value \(v\), and their sum is \(h(v)\). This absorption has boundedly many summands. In \eqn{eq:block} use the rank fragment when \(|S|<d\). If both restrictions are short, use Lemma~\ref{le:slots}. Otherwise the longer restriction absorbs every \(S\)-word of either side by the preceding argument. The shorter one does too by equality. It either has a bounded number of summands or supplies \(K|A|\) original occurrences itself. Add each block to the opposite side to obtain \(D+P_S+Q_S\).
\end{proof}

Let \(u=\sum_{e\in E}e\), the largest additive idempotent, and put
\[
   \rho(x)=x+u,\qquad G_e=\{x\in A:h(x)=e,\ x+e=x\}\quad(e\in E).
\]
The set \(G_e\) is an additive group with zero \(e\). Indeed it is closed under addition and \(e+(K-1)x\) is an inverse for \(x\in G_e\). On \(R=\rho(A)\) use the inherited addition and the product
\[
                         a*b=\rho(ab)\qquad(a,b\in R).
\]
For \(x,y\in A\), the elements \(xu,uy,u^2\) are additive idempotents below \(u\). Distributivity gives \((x+u)(y+u)+u=xy+u\), so \(\rho(x)*\rho(y)=\rho(xy)\). Also \(\rho(x)+\rho(y)=\rho(x+y)\). The semiring laws pass to \(R\) by surjectivity. Its additive zero is \(u\), and \(K\rho(x)=h(x)+u=u\), so \(R\) is a ring, possibly without identity.
\begin{thm}\label{th:fibres}
Assume the interchange hypothesis, and suppose \(R\) is commutative. Let \(h(V_X(d))=\{e_X\}\) for every \(X\). Suppose \(\rho\) is injective on \(G_0\) and each \(G_{e_X}\). Assume either
\begin{enumerate}
\item \(e_X\le h(v)\) for every \(v\in M_X\), or
\item \(x+h(x)=x\) and \(E\) is FB.
\end{enumerate}
Then \(A\) is FB.
\end{thm}
\begin{proof}
For each nonempty \(S\) choose a word \(v_S\) of support \(S\) and length at least \(d\). Write \(g_S=h(v_S)\). All words \(w\) of this support and length at least \(d\) satisfy \(h(w)=g_S\). On an assignment nonzero on \(S\) both sides take the value \(e_X\) for the set \(X\) of assigned values. If a letter is zero both sides vanish. These equalities follow from one finite fragment of Lemma~\ref{le:slots}, since \(h(w)=Kw\).

Suppose \(A\models P=Q\) and \(|S|\ge d\). In the ring \(R\), specialization to zero and subtraction give the identity of functions
\[
 P_S-Q_S=\sum_{T\subseteq S}(-1)^{|S|-|T|}(P|_T-Q|_T)=0 .
\]
A word with support \(U\subseteq S\) contributes with coefficient
\(\sum_{U\subseteq T\subseteq S}(-1)^{|S|-|T|}\), which is one for \(U=S\) and zero otherwise. At any assignment into \(A\), let \(e\) be the value of \(g_S\). Both \(g_S+P_S\) and \(g_S+Q_S\) take values in \(G_e\), also when one block is empty. Their images under \(\rho\) agree since \(\rho(e)=u\). Injectivity on \(G_{e_X}\), or on \(G_0\) if a letter is zero, proves
\begin{equation}\label{eq:fibreblock}
                       g_S+P_S=g_S+Q_S .
\end{equation}

We prove that finitely many identities imply all these block identities. Work in commuting variables \(x_1,x_2,\ldots\) over \(\mathbb Z/K\mathbb Z\). Consider the polynomials vanishing on \(R\) whose monomials all have the same nonempty support and degree at least \(d\). Compare monomials by the exponent at the largest index where they differ. A descending sequence uses only the finitely many indices up to the largest in its first term. On those indices the order is lexicographic from the largest index down, hence well-founded. It is preserved by multiplication and by strictly increasing renamings.

Encode a monomial by its exponent string up to its last nonzero exponent, including intervening zeros. Higman's lemma for the alphabet \((\mathbb N,\le)\) says that in every infinite sequence of these strings some earlier string embeds in a later one as a componentwise smaller or equal subsequence \cite{Higman}. Such an embedding is exactly divisibility after a strictly increasing renaming. For each nonzero leading coefficient choose finitely many vanishing polynomials whose leading monomials cover all leading monomials with that coefficient under this divisibility. Otherwise one could successively choose an uncovered monomial and obtain an infinite sequence with no such pair. There are only \(K-1\) coefficient choices. Given a relation, rename one chosen polynomial, multiply by the quotient monomial and subtract. The leading coefficients agree, so no division of coefficients is needed. Every term of the subtracted polynomial has the same support as the cancelled monomial and still has degree at least \(d\). The remainder vanishes on \(R\) and has smaller leading monomial unless zero. Descent expresses every relation by these operations on the chosen ones.

For a chosen relation \(\sum_\alpha c_\alpha x^\alpha\) of support \(T\), take representatives \(0\le c_\alpha<K\) and one ordering \(w_\alpha\) of each monomial. Include the semiring identity
\[
                      g_T+\sum_\alpha c_\alpha w_\alpha=g_T .
\]
Its validity follows from the same fibre argument with an empty right block. Upon renaming, the new guard equals the guard of the renamed support by the long-word projection identity. Multiplying by a nonempty word \(m\) sends the guard to \(h(v_T)m=h(v_Tm)=g_{T\cup\supp(m)}\). When the quotient monomial is empty, no multiplication is required. If \(w'\) permutes the letters of a long word \(w\), then \(g_S+w=g_S+w'\) by commutativity of \(R\) and injectivity on the fibre. All such reorderings follow from Lemma~\ref{le:slots}, with a uniform bound on occurrences.

At fixed \(S\) the sums \(g_S+V\), with every word of \(V\) long and of support exactly \(S\), modulo the identities just described, form an additive group. Its zero is \(g_S\) because \(2g_S=g_S\). Each generator \(g_S+w\) has inverse \(g_S+(K-1)w\), by \(Kw=g_S\). Thus coefficient reduction modulo \(K\), addition and subtraction in the descent are equational deductions between these sums. Applying the descent to \(P_S-Q_S\) and adding back \(Q_S\) yields \eqref{eq:fibreblock}.

Put \(b=K|A|\). In case (1), any \(b\) occurrences in a restriction to \(S\) absorb \(g_S\). On a nonzero assignment at least \(K\) of them have one value \(v\in M_X\), and \(h(v)+e_X=h(v)\). If both restrictions have fewer than \(b\) occurrences, Lemma~\ref{le:slots} applies directly to \eqref{eq:block}. Otherwise the longer side can acquire \(g_S\) using \(b\) positions. The shorter side also absorbs it by equality, and uses either \(b\) positions of its own or its entire bounded sum. Insert \(g_S\) on both sides, use \eqref{eq:fibreblock} beside \(D\), and remove \(g_S\). Supports smaller than \(d\) use Lemma~\ref{le:rank}.

In case (2), lift a finite basis of \(E\) as in Lemma~\ref{le:maps}. It proves \(h(P)=h(Q)\). Since \(x+h(x)=x\), one may keep \(h(P)+h(Q)\) on both sides. Whenever \(P_S\) or \(Q_S\) contains a word and \(|S|\ge d\), this common sum already contains a copy of \(g_S\) after projection. For \(|S|<d\), insert the restriction of the common sum to \(S\), apply Lemma~\ref{le:rank} there, and remove the inserted restriction using idempotence. This proves every step of the support induction.
\end{proof}

In particular if \(E\) is a distributive lattice under join and meet, then \(h(v_S)\) is the meet of its letter images, \(d=1\), and (1) holds. It suffices to check interior interchange, commutativity of the quotient product and fibre injectivity. This gives 280 catalogue entries. The general form gives 18 further entries.
\section{Thresholds for the absorption of a long word}\label{sec:threshold}

Fix a word \(w\) with support \(S\). In this section \(P\) is a sum of words with supports contained in \(S\). We first derive all valid identities
\begin{equation}\label{eq:abs}                    P+h(w)=P .
\end{equation}
By a bounded witness we mean a bounded number of \emph{positions} of \(P\). Selecting a position for two purposes leaves one copy of that occurrence. An idempotent term already obtained may be duplicated.

\begin{lem}\label{le:phase}
Suppose all valid instances of \eqn{eq:abs} for sufficiently large supports follow from a finite set of valid laws. If \(A^d\subseteq E\) for some \(d\), then \(A\) is FB. The same conclusion holds under interior interchange if, for some \(d\), all \(X\), all \(a,a'\in V_X(d)\) and \(v\in M_X\) satisfy
\begin{align}
 a+h(v)+h(a)&=a+h(v), \nonumber\\
 h(a)+pa&=h(a),\qquad
 h(a)+h(a')+a=h(a)+h(a')+a'.                    \label{eq:phase}
\end{align}
Here \(p\) is the least common multiple of the eventual additive periods of the multiplicative idempotents of \(A\).
\end{lem}
\begin{proof}
Use \eqn{eq:block}, treating bounded supports by Lemma~\ref{le:rank}. In the first case include \(x_1\cdots x_d=h(x_1\cdots x_d)\). Each long \(S\)-word is then its own \(h\)-image by grouping it into \(d\) nonempty blocks. Its own side absorbs it, hence the other side does too. Add the two blocks to one another.

In the second case use Lemma~\ref{le:slots} when both restrictions contain fewer than \(K|A|\) occurrences. Otherwise, under any assignment nonzero on \(S\), their common value \(z\) absorbs \(h(v)\) for a value \(v\) repeated at least \(K\) times on the longer side. For each original \(S\)-word of value \(a\) we can write \(z=a+t\), using its own side. The first identity in \eqn{eq:phase} gives \(z+h(a)=z\). With a zero in \(S\) this also holds. By hypothesis the two sides can thus acquire all original \(S\)-word projections as a common sum \(H\). Next to \(H\), use the last identity to replace every \(S\)-word by one representative \(u\). This is a bounded-summand step.

For a multiplicative idempotent \(c\), assign \(c\) to all variables of \(S\). Every word within the restriction contributes \(c\). Equality of two additive multiples of \(c\) implies congruence of their coefficients modulo its eventual period, also for coefficient zero. The identical occurrences of \(D\) can be subtracted from the \emph{counts}. It follows that the two block sizes agree modulo \(p\). The middle identity in \eqn{eq:phase} removes \(p\) copies of \(u\) next to \(H\). Undo the temporary insertions on the two sides after aligning the blocks.
\end{proof}

For \(j\) a nonzero join-irreducible of \(E\), let \(U_j=\{a:a+j=a\}\). Membership persists under addition of an arbitrary element. Let \(C\) range over all one-hole contexts with parameters in \(A\). Define
\[
 a\le_j b\quad\Longleftrightarrow\quad
 \bigl(C(a)\in U_j\ \Longrightarrow\ C(b)\in U_j\bigr)\quad\text{for all }C.
\]
The empty context is included. Taking successive inverse images of \(U_j\) under all one-step translations \(z+t,zt,tz\) gives every required test set and terminates in the power set of \(A\). Composition makes all translations monotone. The quotient by mutual comparability \(a\le_j b\le_j a\) is a finite poset \(D_j\) on which the operations and the membership test are well-defined.

The following optional splitting law is tested in \(E\). Choose \(s(x)=x^r\) multiplicative and idempotent under composition, and \(k\ge2\), such that
\begin{equation}\label{eq:split}
 u_1\cdots u_k=\sum_{i=1}^k u_1\cdots u_{i-1}s(u_i)u_{i+1}\cdots u_k .
\end{equation}
The variables here range over \(E\), so the actual laws for \(A\) are their lifts by \(h\). In \(h(w)\), group \(k\) successive unpowered positions and their intervening powered positions into \(k\) nonempty blocks, one such position per block. Applying \eqn{eq:split} replaces at least one further position by \(s\) in every resulting term. Repeating gives a sum of products \(W\) of \(s(h(x))\)'s with at most \(k-1\) exceptions \(h(x)\). In the unsplit case take every factor to be \(h(x)\), with no exceptions. Each \(W\) is a single \(h(v)\) and \(W\le h(w)\).

There are two tests for an individual \(j\).
\begin{enumerate}
\item Read positions of \(W\) independently, temporarily allowing separate values in \(D_j\) even at occurrences of the same variable. Retain the prefix product \(a\), the set \(D\) of products obtained by strictly lowering one input, and the number of exceptions used. With position function \(f\), an input \(b\) sends these first two coordinates to
\begin{equation}\label{eq:min}
       af(b),\qquad \{tf(b):t\in D\}\ \cup\ \{af(c):c<_j b\}.
\end{equation}
At the first position use \(f(b)\) and \(\{f(c):c<_j b\}\). Accept if \(a\in U_j\) and \(D\cap U_j=\varnothing\). On the reachable part leading to acceptance require each cyclic strongly connected component to be a single directed cycle, counting parallel input edges. In a run of ordinary positions at most one cyclic component may be visited. Require also that every nonempty subset of the labels on the cycles, taken together, that has a common upper bound has a least upper bound in \(D_j\).
\item Alternatively take a word \(t(x,y)\) using both variables and a number \(b\ge2\). Write \(T_b\) for its left iteration on \(b\) letters. Require the law
\[
                 h(T_b(x_1,\ldots,x_b))\ab x_1+\cdots+x_b .
\]
For each \(X\) with \(j\le h(z)\) for some full-\(X\) word \(z\), set \(M=h(M_X)\). Start at \((a,a)\), \(a\in M\), and close under
\[
               (v,u)\longmapsto(v+a,t(u,a)),\qquad a\in M .
\]
Require \(j\le v\Rightarrow j\le u\) at every reachable pair.
\end{enumerate}

\begin{prop}\label{pr:threshold}
Under interior interchange, if every \(j\) passes one of these two tests for the chosen splitting pattern, all valid instances of \eqn{eq:abs} follow from finitely many valid identities.
\end{prop}
\begin{proof}
Fix the pattern of ordinary and exceptional positions in \(W\), and first treat its positions as independent. The assignments with value in \(U_j\) form an upper set. If lowering several coordinates preserves membership, restoring all but one preserves it as well. Thus \eqref{eq:min} accepts exactly the minimal position assignments.

Let \(N\) be the number of states on paths from the initial state to an accepting state. In any interval of ordinary positions, a path visits at most one cyclic component. Inside such a component the path follows a single directed cycle until it leaves. Delete its full laps, retaining the entry point and the place of deletion. The segment left inside the component is shorter than a lap. States outside it do not recur, so the shortened path has length at most \(2N+2\). For a fixed interval length, a shortened labelled path and the marked place determine the deleted laps, since their number is the length deficit divided by the cycle length. Parallel edges have been counted separately. There are at most \(k\) ordinary intervals and \(k-1\) exceptional edges in the split case, and a single interval otherwise. The number of minimal position assignments is therefore bounded by a constant depending only on the finite labelled graph and the allowed number of exceptions.

Now identify positions that carry the same variable. For one minimal position assignment let \(L_x\) be the set of labels at the occurrences of \(x\). A genuine assignment dominating this path must give \(x\) a common upper bound of \(L_x\) in \(D_j\). If none exists, discard the path. If all labels in \(L_x\) are cycle labels, they have a least upper bound by hypothesis. For the other variables choose any minimal common upper bound. Each such variable has an occurrence outside the deleted laps, so their number is bounded by the total length of the shortened paths and the exceptional edges. Each has at most \(|D_j|\) choices. This gives a uniformly bounded list of assignments to the variables, regardless of their multiplicities. Each listed assignment dominates its position assignment and hence gives \(W\in U_j\). Conversely, any genuine assignment giving \(W\in U_j\) dominates a minimal position assignment by finiteness. For each \(L_x\) choose a minimal upper bound below its actual value. The resulting listed assignment lies below the given one.

At a listed assignment choose representatives in \(A\). Since \(P+h(w)=P\) and \(j\le W\le h(w)\), the value of \(P\) belongs to \(U_j\). Sum its original occurrences in order starting at zero. If two partial sums coincide, removing the intervening occurrences leaves the final sum unchanged. Iteration gives at most \(|A|-1\) positions with the same value. Their sum still belongs to \(U_j\) at every greater assignment, by monotonicity in \(D_j\). Take the union of these sets of positions over the bounded list, counting each position once. Membership in \(U_j\) persists under addition, so this fixed subpolynomial absorbs \(j\) whenever \(j\le W\).

For test (2), if \(P\) has fewer than \(b\) positions, Lemma~\ref{le:slots} proves \eqref{eq:abs} directly. Otherwise use \(b\) original positions to adjoin one folded projection, keeping all originals. Fold that projection with \(b-1\) further originals until all are included. A final short batch can be padded with distinct previously used original positions. Within each application no original position is duplicated. Because \(h\) preserves products, the resulting projection \(h(V)\) is the iterated \(t\)-product on the list of projected originals, with possible final repetitions. For an assignment giving \(j\le W\), no variable of \(S\) is zero. Their actual values form \(X\), and \(w\) supplies the required full-\(X\) word. Projecting \eqn{eq:abs} gives \(j\le h(P)\). The folded input list has join \(h(P)\), including after padding, so the pair test gives \(j\le h(V)\).

Let \(D_0\) be the union of the selected original positions, together with the final folded projection for each \(j\) of the second kind. At any assignment, \(D_0\) absorbs each nonzero join-irreducible below \(W\). In the finite join semilattice \(E\) their sum is \(W\), with empty sum when \(W=0\). Thus \(D_0+W=D_0\). Both sides have a bounded number of word occurrences, since a projection \(h(v)\) contributes \(K\) copies of one word. Apply Lemma~\ref{le:slots} beside the other summands, then undo the folds in reverse order. This proves \(P+W=P\) for each summand in the split expansion of \(h(w)\), and hence \(P+h(w)=P\).
\end{proof}

For the threshold entries of Appendix~\ref{app:register} it suffices to try \(m,d\le3\), \(k,r\in\{2,3\}\) or no splitting, \(t=xy\), and \(b=2,3\). The three-place start is used for \(604,607,2251,2252\). As a small example, in entry 20 there is no split, \(m=d=2\), and the two thresholds are the elements labelled 2 and 4. For each, the equivalence classes have representatives \(0,2,3,4\). The productive states in \eqn{eq:min} comprise two states for the former and three for the latter. All their cycles are loops. Lemma~\ref{le:phase} gives 386 entries by eventual idempotence of products and 190 by \eqn{eq:phase}.
\section{Parity and affine combinations}\label{sec:regular}

\subsection{Regular addition}
Suppose \(3x=x\). Now \(h(x)=2x\), \(x+h(x)=x\), and the fibre above \(e\) is an additive group of exponent two. In the 31 regular entries considered first, \(E\) is FB and some \(c^2=c\) satisfies \(c\ne2c\). Lift a basis of \(E\) and keep \(H=h(P)+h(Q)\) on both sides of a valid equation. Any original word projection can be inserted beside \(H\). Giving \(c\) to the letters of \(T\) and zero to the others shows that the numbers of surviving occurrences have the same parity. Subtract the counts on proper subsets of \(T\) in \(\mathbb F_2\). Thus the numbers on \emph{each exact support} have the same parity.

In nine entries, for \(u,v\) of the same support,
\begin{equation}\label{eq:translate}
                  h(u)+h(v)+u=h(u)+h(v)+v .
\end{equation}
Use \eqn{eq:word} to test pairs of values in \(V_X(1)\). Next to \(H\) all words on one support can now be replaced by the same word. Pairs disappear since \(2u=h(u)\). Lemma~\ref{le:slots} applies with \(m\le2\).

In eighteen other entries distinguish the first or last variable \(t\) of a word when it occurs just once. Attach the mark \(t\) in that case, and leave the word unmarked otherwise. Four further entries, \(256,258,260,262\), satisfy, with \(s(x)=x^2\),
\begin{equation}\label{eq:ternary}
 s^2=s,\qquad s(xy)=s(x)s(y),\qquad xy=s(x)y+xs(y)+s(x)s(y).
\end{equation}
Split two still unpowered positions as in \eqn{eq:split}. In each final summand at most one position is unpowered. A summand has at most one simple variable. If it has one, mark that variable. The resulting terms preserve support and all distributive multiplicities.

For all 22 entries the following argument applies. Fix \(S\). A mark \(t\) is masked when an original word on either side with support contained in \(S\) omits \(t\). In 4545 use a word whose first letter differs from \(t\), in 4551 one whose last letter differs from \(t\). References to originals in the four split entries mean the terms after expansion. For an unmasked \(t\) find \(\alpha,\beta,e\) such that, at \(t=\beta\) and ordinary letters \(=\alpha\), adding \(e\) sends the two classes (marked \(t\), all others) of surviving words respectively to distinct \(g_1,g_0\in G_e\). Test only words containing \(t\), or beginning or ending with \(t\) for the two endpoint exceptions. Assigning zero off \(T\subseteq S\) gives the translated sum \(n g_0+l(g_1-g_0)\) in the group, where \(n\) counts the survivors and \(l\) those marked \(t\). In the catalogue labels the tuple \((\alpha,\beta,e,g_1,g_0)\) is \((4,1,0,1,0)\) for the sixteen marked entries below 300 and \((4,3,2,3,2)\) for the six above 4500. Total parity is known, so \(l\) has the same parity on both sides. Subtract proper-support counts to obtain equality of marked parity on \(S\).

It remains to identify the words of each parity class. Words with the same mark satisfy \eqn{eq:translate}. For each nonempty set \(X\) of nonzero assigned values choose \(r_X\in A\) such that \(h(u)+u=h(u)+r_X\) for unmarked full-\(X\) words. For a marked word \(u\) and masking word \(z\) require \(h(u)+h(z)+u=h(u)+h(z)+r_X\). The last two comparisons are comparisons of values. To test them by \eqn{eq:word}, separate the marked label from a set of ordinary labels, allow equal actual values, truncate the multiplicity of the mark at two, and retain both endpoint labels. A masking word may use a subset of the ordinary labels. In the split case read an ordinary powered block as two copies and allow the one unpowered position. These finite tests on the entries designated in Appendix~\ref{app:register} use only enumeration of \(\alpha,\beta,e,r_X\in A\). To compare two masked or unmarked words, take both their projections and, for each masked word, the projection of one original summand that masks it. Adding these at most four projections to either word gives the same value, by comparison with the common \(r_X\). With a zero in \(S\) both words are zero. Thus next to \(H\) these words form one interchangeable class, and each unmasked mark forms another. Each class has matching parity, the first by subtraction from the total. Replace, cancel pairs, and remove \(H\). All replacements have at most nine occurrences on a side. This proves completeness in arbitrary rank.

\subsection{Two additive groups}
In entries \(217,220,221,222,223,272,273,274,275,276\) the retraction \(r(x)=61x\) has four-element image. Its additive group components are \(\{0,k\}\) and \(\{e,g\}\), with respective zeros \(0,e\). Every element of the upper fibre \(B=h^{-1}(e)\) absorbs \(k\) under addition, and two members of \(B\) sum into \(\{e,g\}\). In the image \(g^2=g\), \(e^2=eg=ge=e\), \(k^2=ke=ek=0\). The pair \((kg,gk)\) is \((k,0),(0,k)\) or \((k,k)\). A word on the upper group gives \(g\) exactly when all its letters give \(g\). A word with a kernel input gives \(k\) exactly when one position is \(k\), all others are \(g\), and that position is respectively first, last, or arbitrary.

For \eqn{eq:block} put \(H=h(v_S)\). It gives \(e\) on all-upper assignments and zero otherwise. Two original positions on either side suffice to add \(H\), since their sum on an all-upper assignment is regular. A side with fewer positions either has bounded size itself or absorbs \(H\) by equality with the other. When both are short use the bounded identity directly. Next to \(H\), replace each \(S\)-word by \(r(v)=v+H\), keeping \(D\) unchanged. For \((k,k)\) use \eqn{eq:ternary} inside the image of \(r\). It holds there by the displayed multiplication. After splitting, take the unique simple variable as mark. For the other two cases mark the designated endpoint if simple.

An original \(z\in D\) omitting \(t\) masks \(t\). Giving all letters value \(g\) determines total block parity. For an unmasked \(t\) give it \(k\), all others \(g\). All of \(D\) now evaluates in the lower group and can be cancelled there. Precisely the words marked \(t\) contribute \(k\). These are the class parities. To replace two masked or unmarked words keep an omitting original for each masked mark. If their \(r\)-values differ, one is \(k\) and the other zero. The word taking \(k\) has a masked mark, and all other letters have \(r\)-value \(g\). Its omitting original takes a value in \(B\) and hence absorbs \(k\), also when that original lies outside the image of \(r\). With equal unmasked marks the two \(r\)-words already agree. These replacements use at most two original positions and one \(r\)-word on either side. Now \(2r(v)=H\) eliminates pairs. This proves the ten entries.

\subsection{An explicit vector example}
In \(\Zt{4707}\) the four nonzero elements form \(V=\FF^2\) additively, with \(xy=\lambda_x y\) for \(x=(\lambda_x,\mu_x)\). Its zero vector is the element labelled 1. The semiring zero is an additional element. The following six identities form a basis relative to the semiring axioms.
\begin{equation}\label{eq:vectorlaws}
\begin{gathered}
 xyz=yxz,\qquad x^2y=xy,\qquad 3x=x,\\
 2x^2=2x,\qquad 2xy=2yx,\qquad 2x+2xy=2x .
\end{gathered}
\end{equation}
The coefficient in \(2xy\) counts two summands. The identities follow by vector multiplication and the zero rules. Before the last letter \(t\), the first two laws permute and remove repeated factors. The resulting prefix is specified by its set \(F\), which may include \(t\). At vector inputs the second coordinate is \(\mu_t\prod_{x\in F}\lambda_x\). Distinct normal words give distinct square-free monomials, including the literal \(t\). These monomials are linearly independent as Boolean functions, by evaluating on indicator vectors and subtracting over proper subsets. Thus each normal word has the same parity in equal polynomials. The terms \(2P\) record the minimal supports. Giving the inner zero to a chosen subset and the outer zero elsewhere detects whether that subset contains a surviving word. The last three laws identify \(2w\) by support, and let the projection for a smaller support absorb that for a larger support. Indeed the doubled multiplication is commutative under the projection, repeated letters can be removed, and the absorption law extends by substituting a product for \(y\). Since \(3x=x\), each polynomial is the sum of its odd normal words and \(2P\). This proves completeness. Reversal gives the basis of \(\Zt{4708}\).

\subsection{The power semiring of the two-element group}
Write \(X=2x,Y=2y,Z=2z\). For each of \(\Zt{653},\Zt{1520},\Zt{1522}\) the following ten laws form a common complete basis relative to the semiring axioms.
\begin{equation}\label{eq:ten}
\begin{gathered}
 xy=yx,\quad 3x=2x,\quad 2xy=xy,\quad x^4=x^2,\\
 x+x^2=2x+x^2,\quad x+x^3=2x+x^3,\quad
 x^2y+xy^2\ab x+y,\\
 X^3=X,\qquad XYZ\ab X+Y+Z,\qquad X^2Y\ab X+Y .
\end{gathered}
\end{equation}
Their image \(E=2A\) is \(\mathcal P(C_2)\) with union and setwise group addition. In this image commutativity and the last three laws, with ordinary variables, are complete. Cubing fixes each of the four subsets. For three singletons their product is one of them, and for singletons the product with a doubled factor is the remaining factor. An empty input kills the product and a full input makes the join full. This proves soundness. For completeness, given \(w\ab P\), keep just the words on \(S=\supp(w)\) or its subsets. Their supports must cover \(S\), by putting the full group on a missing variable and the identity singleton on all others. Their multiplicity vectors modulo two must affinely span the vector of \(w\), since otherwise a linear functional constant on the former and different on the latter gives a separating singleton assignment. Conversely choose an odd subfamily representing the target vector, repeatedly join three words into their product, and add missing variables to the result \(u\) by \(v^2u\ab v+u\), using original \(v\)'s. The final word has the correct support and parity and reduces to \(w\) by commutativity and \(x^3=x\). Every polynomial identity in the image follows by applying these absorptions in both directions.

For the lift, the tables have just one nonidempotent \(c\), and \(c+b\ne c\) for every nonzero \(b\). The nonzero part is closed, and \(g(u,v)=u^2v+uv^2\) has value \(h(u)+h(v)\) when both inputs are nonzero. These facts and \eqn{eq:ten} follow by substitution in the printed tables. Reduce a repeated literal to \(2x\), and one sharing its singleton support with a nonliteral word to \(2x\) using the fourth through sixth laws. Every word of length at least two already equals its projection. The surviving lone literals on the two sides coincide, as seen by assigning \(c\) to the literal in question and zero elsewhere. For a projected target on support \(S\), restrict the opposite side to its positions \(q_i\) within \(S\). An empty side cannot absorb the target, nor can one lone literal (put all letters at \(c\)). A single projected term is handled in \(E\). Otherwise introduce \(g(q_i,q_j)\) for all distinct pairs of positions. Their sum \(G\) is projected, equals \(h(\sum q_i)\) when all letters of \(S\) are nonzero, and absorbs the zero target at every other assignment. Hence \(G+h(w)=G\) holds by a projected identity and follows from the image basis. Undo the pair insertions. Each side can now acquire the projected words of the other, proving the claim.
\section{Original summands and exceptional positions}\label{sec:zero-layers}

\subsection{Word values on the positive idempotents}\label{sub:positive}
For the following 87 entries let \(B=E\setminus\{0\}\). A positive assignment here means \(h(x)\in B\) for every relevant letter. A word projection vanishes if one of its letters has zero projection. On \(B\), write \(T\) for the top, \(a,b\) for the remaining labels when there are three. In a chain \(b<a<T\). In a flat order \(a+b=T\). After reversing words when necessary, the following list gives the value of a word of length at least two. Each assertion on all words follows by adjoining one letter to the binary table.
\begin{center}\small
\begin{tabular}{@{}rp{.79\linewidth}@{}}
\toprule
Types&Value on \(B\)\\ \midrule
7&Always \(T\).\\
7&A pair of \(b\)'s gives \(a\). All other pairs and all longer words give \(T\).\\
15&\(b\) if every position is \(b\), otherwise \(T\).\\
8&\(a\) if no position is \(T\), otherwise \(T\) (chain).\\
8&In a flat order, \(b\) if the first position is \(b\), otherwise \(T\). In a chain, \(T\) if it is \(T\), otherwise \(a\).\\
30&The last value if all earlier positions are \(b\), otherwise \(T\).\\
12&The first value different from \(a\), or \(a\) if none occurs (chain).\\ \bottomrule
\end{tabular}
\end{center}
Single positions keep their value. We prove \eqn{eq:abs} for \(|S|\ge3\). Lemma~\ref{le:phase} then applies, using \(A^d\subseteq E\) or \eqn{eq:phase} with \(p=1\) as specified by the tables. In 61 entries the sum of any two elements with positive projections is idempotent, hence equal to the join of their projections. In the other 26, \(A\setminus E=\{c\}\), \(2c=h(c)\), \(c+h(c)\ne c,\ c+T\ne c\), and \(A^2\subseteq E\). A repeated literal can be replaced by its projection. If \(c+e=c\) for \(e\in B\), then \(e<h(c)\). Otherwise \(c+e=h(c)+e\). These facts distinguish an original literal from its projection.

First consider the first five rows. Write \(C\) for the union of the original supports, and \(N\) for the union taken over nonliteral originals only. For constant products an original nonliteral word is necessary (give all letters the lower value) and suffices in the positive image. For the second row in a chain one needs an original of length at least three, by assigning all letters \(b\). In a flat order there is one further possibility, a literal \(x\) and a quadratic original containing \(x\). In the absence of both alternatives, giving \(b\) to the letters in quadratics and \(a\) to the others separates. If the quadratic gives \(a\), the common letter gives \(b\), so the two witnesses have join \(T\).

In the third row the flat case requires \(C=S\) and a nonliteral original, and the chain case requires \(N=S\). For the fourth row one needs \(C=S\) and a nonliteral original. For necessity use one missing letter at \(T\) and the others at \(b\). To detect \(N\) in the chain of the third row use \(a\) instead of \(T\). Constant \(a\) in the flat case and constant \(b\) in the fourth row distinguish an all-literal side. Start with a nonliteral word and concatenate originals until all the required letters occur. Use only nonliteral originals where \(N=S\). At each step the projection of the concatenation is absorbed by the two witnesses. Indeed, in the flat case a current \(b\) and a new \(a\) have join \(T\). In the fourth row the current word already gives \(a\) unless a letter is \(T\). In the fifth row a same-first original and a nonliteral original suffice, possibly the same position. Give the target first letter \(T\), all others \(b\), to detect a missing endpoint. A constant assignment detects absence of a nonliteral word. These tests permit a witness containing a variable fewer times than the target.

In the sixth row put \(I(v)=\supp(v\text{ with its last position removed})\), \(t(v)=\operatorname{last}(v)\), \(J=\bigcup I(v)\), \(F=\{t(v):v\in P\}\). Necessarily \(C=S\), by the missing-letter test. In a chain, putting one letter at \(a\) and the others at \(b\) gives \(I(w)\subseteq J\). Keep all nonliteral originals and, only if needed, the literal \(t(w)\). If the last letter of a word \(u\) is already internal to \(u\) or to a second word \(v\), concatenate \(uv\). In the first case take any other \(v\). The internal set is precisely \(I(u)\cup I(v)\), and the new projection is at most the join of the old values. If this union condition no longer allows concatenation, every remaining last letter lies outside the internal union, hence must be \(t(w)\). Combine \(ut,vt\) as \(uvt\) keeping that last letter. A remaining lone \(t\) can be discarded alongside a nonliteral word ending in \(t\). The final word has support \(S\) and includes \(I(w)\) internally. When its value is \(b\) all letters are \(b\). When it is \(a\) the sole possible exception to \(b\) is a simple last letter of \(w\). Thus it dominates the target.

In the flat case, if \(J\cap F=\varnothing\), put \(J\) at \(b\) and \(F\) at \(a\). Necessarily \(I(w)\subseteq J,\ t(w)\in F\), whence \(F=\{t(w)\}\). Merge words ending in that letter as above. If \(q\in J\cap F\), choose an internal and a final witness for \(q\). When their join is below \(T\), the two words must have equal values. Their internal letters are \(b\), so the shared \(q\) forces the common value to be \(b\) and every letter of the two words to be \(b\). Their sum thus absorbs the projection of the square of their concatenation. A single word providing both occurrences already has the stated property. Successively merge each remaining position with this square and square the concatenation. A value below \(T\) can persist only when all letters seen have value \(b\). At full support this projection dominates the target.

Here are the details of lifting these operations. In the 61 two-input entries keep two distinct original positions when the chosen witnesses have yet to be projected. A single original in the whole restriction is already a bounded equation. An idempotent witness is reusable. A local concatenation has support including that of its premises, so a zero projection there causes no difficulty. For the one-transient entries first merge all available projected terms. A missing letter \(x\) now occurs only in one literal. In the all-\(b\) flat row or the crossed last-position case, give \(x\) value \(c\) and all other letters \(b\). If \(c+b=c\), then \(h(c)\ne b\), the target is \(T\) or \(h(c)\), and the original sum is \(c\), a contradiction. Thus \(c\) can be merged with the intermediate \(b,T\) value. At a crossing its final witness may itself be a literal \(q\). If \(q=c\) and \(h(c)\ne b\), the internal witness is already \(T\). If \(h(c)=b\), no positive idempotent is fixed by \(c\) in the flat order. In the chain internal-set case only a missing simple last \(t\) needs a literal. Put \(t=c\), others \(b\). Again \(c+b=c\) would miss \(h(c)\). The already merged word on the other variables has all its letters internal, so gives \(b\) or \(T\). For the no-\(T\) row repeat the argument with background \(a\). If \(c+a=c\) and \(h(c)=T\) a missing literal is impossible, and if \(h(c)<T\) the new value stays \(a\) when the old word gives \(a\). In the cubic flat case a quadratic giving \(a\) and containing \(x\) forces \(h(x)=b\). If \(x=c\) then \(c+a\ne c\). A quadratic giving \(T\) is covered by \(c+T\ne c\). In each case the inserted term is idempotent, its premises stay in place, and all temporary insertions can be removed after the target is derived. The number of terms at each insertion is bounded, so Lemma~\ref{le:slots} applies to these 75 entries.

For the last row of the table, list the variables in order of first occurrence in \(w\). For each \(x\) there must be an original containing \(x\) with all letters before its first \(x\) earlier in this list. Put the earlier letters at \(a\), \(x\) at \(T\), and the rest at \(b\) to see necessity. Here one cannot assume interior interchange. Words of length at least two with the same first-occurrence order reduce to each other by \(x^2y=xy,\ xy^2=xy,\ xyx=xy\), leaving a square for each pure power of degree at least two. Inside the projection \(h(x^2)=h(x)\). These word laws delete a repeat by taking the intervening word as a factor, or by using an adjacent-repeat law. All words of length at least two equal their projections.

For the two-input lifts and the lifts with \(h(c)=a\) use the four laws
\[
                  pr[q][s]\ab p[q]+r[s].
\]
Brackets mean that the indicated factor is present or omitted in the law itself. The first nonmiddle value in the interleaving comes from one of the two inputs. If a sum remains \(c\) with \(h(c)=a\), the other input has projected value \(b\), which is preserved. Starting with a witness for the first letter, let \(p\) be the prefix already arranged. Cut the next witness \(r[s]\) just after its first required \(x\). In \(pr[q][s]\) all the preceding letters of \(r\) have already occurred in \(p\). The next new letter is \(x\). Iterate, keeping the originals. If the same original is needed twice at the initial step, it has length at least two and equals its idempotent projection.

In the remaining lift \(h(c)=T,\ c+b=c\). Regard repeated literals and nonliteral originals as projected. If there is no projected witness for the next \(x\), give \(x\) value \(c\), the earlier set \(U\) value \(a\), and the others \(b\). A projected word cannot give \(T\) at this assignment. Hence there must be the lone \(x\). In addition \(c+a\ne c\) and there must be a second original \(z\) supported in \(U\), since only such an original can give \(a\). This forces a projected witness at the initial letter. Keep the current word projected. With a projected witness interleave inside the image. With the literal \(x\), insert \(z\) immediately after the arranged prefix \(p\), which leaves the first-occurrence order unchanged, and use the two laws
\[
                 h(pzx[q])\ab h(pz[q])+x+z .
\]
If the right side is idempotent, comparison in the chain proves the law. If it is \(c\), exactly one original input is \(c\) and the other terms are \(b\). For \(x=c\) the \(b\) supplied by \(z\) forces a nonmiddle value before \(x\), and \(h(pz[q])=b\) identifies it. For \(z=c\) the same equality forces a still earlier \(b\). Zero inputs kill the target. These laws advance the prefix by one letter and never require a literal to be copied. They give the required finite fragment for all twelve entries.

\subsection{A transient element above a three-element positive image}
The next 21 entries again have \(A\setminus E=\{c\}\), \(A^2\subseteq E\), \(2c=h(c)\ne c\), \(c+T\ne c\). All nonzero elements have nonzero projection. On a chain \(b<a<T\) the positive word functions of length at least two in the first five entries are as follows. In \(1114,1285\) they give \(T\) if any letter is \(T\), and \(b\) otherwise. In \(1206,2518\) they give \(b\) if all letters are \(b\), and \(a\) otherwise. In 1112 a \(T\) takes precedence, then a \(b\), then \(a\), also for literals. The union of the original supports must be \(S\), as seen by assigning the exceptional letter \(T\), or \(a\) in the second case, against a constant \(b\) background. Concatenate until the required support is covered. For an unprojected missing \(x\) test \(x=c\) against that same background. In the first and third cases \(h(c)=T,\ c+b=c\) rules out such a missing \(x\). In the second case \(c+b=c\) forces \(c+a=c\), since \(h(c)\ne b\) and the target is \(a\). If \(c+b\ne c\), no positive idempotent is fixed by \(c\). Thus a literal can be used whenever required. When starting with two literals, two equal values \(c\) sum to \(h(c)\). With just one \(c\) the same tests apply.

In \(1110,1111,1281,1282,2426,2427\) a \(T\) anywhere takes precedence, otherwise take the first value (orienting the multiplication as necessary). In \(1043,1050,1056,1066\) the order is flat. A first value \(b\) gives \(b\), all-\(a\) gives \(a\), and every other assignment gives \(T\). In \(1116,1156,1287,1317,2434,2470\) the first value \(T\) gives \(T\), all-\(b\) gives \(b\), otherwise \(a\). In all three families validity forces coverage and a same-first original. For the flat family test a missing variable at \(T\) against \(a\), and put all original first letters at \(b\) to test the target head. For the first chain family use a missing variable at \(T\) against \(b\), and the head at \(a\) against \(b\). For the last interchange the two exceptional test values. In the image the concatenation \(uv\) is dominated by \(u+v\) and preserves the first letter. Start from a same-first original, append projected originals, then missing literals.

A lone literal at the required head needs a separate argument. Let \(t\) be the target head and suppose the only same-first witness is a lone \(t\). Set \(t=c\), all others \(b\). In the first chain family, if \(h(c)=a,\ c+b=c\) the original sum cannot reach \(a\). If \(h(c)=T,\ c+b=c\), some projected word must contain \(t\). Use that word first, since it gives \(T\) at \(t=c\). In the flat family \(h(c)=T\). This test forces \(c+b\ne c\). If no projected word contains \(t\), using background \(a\) also forces \(c+a\ne c\). A projected word containing \(t\), when used first, gives \(T\) or \(b\) at \(t=c\). In the last chain family, when \(c+b=c\) there must be an original projected word containing \(t\) and \(c+a\ne c\). Otherwise the same assignment gives \(c\) below the required absorption. That word gives \(a\) or \(T\) at \(t=c\), so it supplies the first insertion. When \(c+b\ne c\) in a chain, use any other original. Two literal occurrences taking \(c\) give \(h(c)\).

Once the head is protected, in the first family a missing literal with \(h(c)=T,\ c+b=c\) is excluded by the \(c,b\) assignment. In the flat family use the \(c,a\) assignment when \(c+a=c\) and the current value \(a\) would be increased. In the last family the only potentially adverse increase is from \(b\) to \(a\). The \(c,b\) assignment for a missing nonhead literal forces \(c+a=c\) whenever \(c+b=c\). These checks prove validity of each bounded insertion on the original algebra. Once support and head agree, the final projected word equals the target. Lemmas~\ref{le:slots} and \ref{le:phase} finish the proof.
\subsection{Two positive layers and intersecting words}\label{sub:intersect}
Suppose \(B=A\setminus\{0\}\) is closed and \(h(B)=\{b<T\}\). Nine entries have constant positive projected product \(T\). A valid \eqn{eq:abs} on \(|S|\ge2\) must have a nonliteral original, by the all-\(b\) assignment. Put \(U=\{v:v+T=v\}\). For \(566,606,893,4214,4594\) the sum of an element of \(B^2\) and any member of \(B\) lies in \(U\). For 609 take two companions. For \(570,916,918\) two nonliteral originals suffice. With just one such word \(u\), its only possible value outside \(U\) is respectively \(v=3,2,3\). This requires all its letters to have the respective value \(c=2,3,3\), and length two in the first two cases. These claims follow by right multiplication of the possible binary products. In each case \(v+b\notin U,\ v+c\in U\). If \(u\) can take the exceptional value, giving its support \(c\) and the rest \(b\) forces a literal from its support. Thus at most three original positions witness each absorption.

In twelve entries the positive projected product is join. Write \(J(v)=h(v)\). Coverage of \(S\) follows by putting a missing letter at \(T\) and the rest at \(b\). The following local tests suffice on the tables. For \(u,v\) sharing a letter, \(J(u)+v\) absorbs \(J(uv)\). So does \(u+v\) when at least one word is nonliteral. To test, for each possible shared value close the product states in \eqn{eq:word} with flags for occurrence of that value and length at least two. Compare each pair of flagged values. For disjoint words \(J(u)+J(v)\) also absorbs \(J(uv)\), since the positive projected product is join. A zero on the combined support kills the proposed insertion.

Group the literal occurrences of a variable into one block, of size at most 64 after applying \(65x=5x\). Each nonliteral occurrence forms a separate block. Join two blocks when their supports intersect. In any component with at least two blocks start with an edge, which has at least one nonliteral endpoint, and insert the concatenation projection. Follow edges to absorb a new block at a time using the already obtained projection and one original occurrence. Merge the projections of completed components. For an isolated block \(z\) with another block elsewhere, give all the outside letters \(b\). Its other summands then sum to \(b\). On positive inputs to \(z\) we conclude \(b+z\) absorbs \(h(z)\) by \eqn{eq:abs}. Hence a previously obtained component projection can absorb the concatenation with this block, since the value of the earlier projection is \(b\) or \(T\).

If all blocks are isolated, fewer than 300 blocks give a bounded original sum. Otherwise choose 300 blocks. Their sum \(D_0\) absorbs the projection of at least one of their values, since each assignment repeats one value at least 60 times. If that projection is \(T\), the projected concatenation is absorbed. If it is \(b\), then \(D_0=D_0+b\). The preceding \(b+z\) test for each chosen block shows \(D_0\) absorbs each \(h(z)\), hence their join. This starts a bounded insertion from which to include the other isolated blocks. The output on all of \(S\) is \(h(w)\). Applying Lemma~\ref{le:phase}, with \(d\le2,\ p\in\{1,2\}\), proves all 21 entries.

\subsection{A single endpoint or an affine witness}
In \(569,585,920,925\), up to reversal, positive multiplication is \(xy=x\) for \(y=c\), and \(xy=h(x)\) otherwise. The only element in the bottom fibre is \(b\), \(h(c)=T\), and two top-fibre values sum to \(T\). The word projection is the projection of its head. For the projected target let its head be \(t\). The assignment \(t=T\), others \(b\), forces a same-head original. Two suffice if present. With a single such word \(u\), a positive evaluation can require help only when \(u\) has top-fibre value \(d\) with \(d+T\ne d\). It must then have \(t=d\) and all later positions \(c\). For each possible \(d\) for which this is consistent, give the other letters of that suffix \(c\), and the rest \(b\). Keep an original with head among the letters so given \(c\) if one exists. Otherwise the other originals all give \(b\), so \(d+b\) absorbs \(T\) and any companion suffices. A one-summand side is covered directly by Lemma~\ref{le:slots}. At an arbitrary evaluation needing help, the selected same-suffix-variable companion has top projection, or the unrestricted companion gives \(b\) or has top projection. Hence these finitely many witnesses work. The length threshold and the period in Lemma~\ref{le:phase} are both one.

In \(1235,1239\) the same multiplication instead has the preserving \(c\) in the low layer. The additive layers are \(\{b,c\}<\{T,d\}\) as in Section~\ref{sec:cycle}. Work in a restriction \eqn{eq:block} and include the occurrences of \(D\) when counting heads. For each head \(x\) choose an \(S\)-word beginning in \(x\), with projection \(H_x\). Two \(x\)-head positions give the same layer and together absorb \(H_x\). One such position also suffices with a different-head companion if the word repeats \(x\) later. When \(x\) is high, the repetition forces \(T\), and when it is low the companion is either higher or in the same layer. A head present on one side is present on the other, by setting it to \(T\) and the rest to \(b\). If it is the sole head, setting all letters to \(c\) distinguishes one position from two or more. With several heads, giving \(x\) value \(d\) and the others \(c\) gives \(d\) exactly when the sole \(x\)-head position has no later \(x\). In all other cases the value is \(T\). Thus the same \(H_x\)'s can be inserted on both sides. They absorb the corresponding full-support words. For each unprotected head, the unique position is either common in \(D\), or has full support on both sides. With more than one head its sequence after its head has support \(S\setminus\{x\}\). The positive word formula gives equal words. With a sole unprotected head the restricted equation is already a word equation. All replacements are bounded.

\begin{prop}\label{pr:affine}
The semirings \(Z_{1046}\) and \(Z_{1048}\) are finitely based.
\end{prop}
\begin{proof}
Their positive additive idempotents are a two-element multiplicative group \(G=\{e,g\}\) and a top \(T\), with \(e+g=T\) and \(T\) absorbing positive products in the image. The remaining positive element \(c\) satisfies \(2c=h(c)=T\) and \(c+T=T\). Exactly one \(f\in G\) satisfies \(c+f=c\). Every word of length at least two is projected. Write \(J(v)=h(v)\). We derive \(P+J(w)=P\) for \(S=\supp(w)\) after restricting \(P\) to \(S\). A single summand is covered by Lemma~\ref{le:slots}. The all-\(e\) assignment excludes an empty side. Giving \(T\) to a missing letter and \(e\) to all others proves that the original supports cover \(S\).

Reduce each repeated literal to its projection, using \(3x=2x=h(x)\). Let \(C\) be the union of the supports of the projected summands. If all summands were distinct literals, giving one variable value \(c\) and all others value \(f\) would give \(P=c\) and \(J(w)=T\). Thus \(C\ne\varnothing\). From two projected summands we may insert \(J(uv^2)\ab J(u)+J(v)\). At equal group values the new word has the same value, and unequal values have join \(T\). A top input also gives \(T\) on the right, and a zero kills the inserted word. Iteration gives a projected word \(H_0\) of support \(C\). In products involving a projection we use its underlying word and apply \(J\) to the result.

Suppose \(x\in S\setminus C\). It occurs only as a lone literal. Give it value \(c\), give all other letters of \(S\setminus C\) value \(f\), and vary the letters of \(C\) in \(G\). If all originals supported in \(C\) had value \(f\), then \(P=c\), in contradiction with \(J(w)=T\). Identify \(e,g\) with \(0,1\in\mathbb F_2\). For the originals supported in \(C\), let \(\pi_i\) be their exponent vectors modulo two. The system \(\pi_i\cdot v=f\) is inconsistent. If \(f=e\), it has the zero solution. Hence \(f=g\). Row reduction gives a sum of equations with left side zero and right side one, so an odd set of the original positions has vector sum zero.

For each of these positions \(u\) insert the projection \(J(uH_0^2)\) beside \(u+H_0\). Its support is \(C\). The projection has the value of \(u\) on group inputs, and a nongroup positive input in \(C\) gives \(H_0=T\). A zero in \(C\) kills the inserted word. The law \(J(uvw)\ab J(u)+J(v)+J(w)\) combines three projected words. At positive inputs three equal group values multiply to that value. In every other positive case a top or two distinct group values give top on the right. Combining the odd set in threes gives a projection \(L\) of support \(C\). It is \(e\) on group inputs and \(T\) on all other positive inputs to \(C\). For each missing letter \(x\), \(L+x\) absorbs \(J(Lx^2)\). The only transient case is \(x=c\), where \(e+c=T\) because \(f=g\). Combining the resulting projections gives a projection \(H\) of full support. When \(C=S\), take \(H=H_0\).

Finally extend each original \(u\) to \(J(uH^2)\) beside \(u+H\). This preserves its parity vector and gives it full support. On group assignments the parity vector of \(w\) lies in the affine span of the original vectors. Otherwise a linear functional constant on those vectors and different on the target would assign them all one group value and the target the other. Choose an odd subset representing the target vector and combine its extended words in threes. The result agrees with \(J(w)\) on group inputs by parity, on positive nongroup inputs by full support, and at a zero by absorption of zero in multiplication. All insertions and this last equality have a uniform bound on the number of word occurrences after expanding \(J\). Lemma~\ref{le:slots} gives them from finite laws. Removing the inserted projections in reverse order proves the absorption. Since \(A^2\subseteq E\), Lemma~\ref{le:phase} gives the result.
\end{proof}
\subsection{One low position}
In \(562,579\) the positive projected layers are \(b<T\), with \(b\) the sole low element, and \(TT=T,\ bT=b,\ Tb=bb=0\), up to reversal. On an all-high assignment any two original positions witness the projected target \(T\), since two high elements sum to \(T\). The only other nonzero target case has a unique simple first letter \(t=b\) and gives \(b\). Select two omitting occurrences if available. Otherwise choose one \(t\)-simple initial occurrence if present. Failing both, the at most one omitting occurrence alone must suffice, since all remaining values vanish. At most four original positions therefore witness \eqn{eq:abs}. Apply \eqn{eq:phase} with \(d=p=1\).

In \(1225,1245,1248,1249\) the layers are \(\{b,d\}<\{T,c\}\). Same-layer sums give the idempotent in the layer and different-layer sums give the higher input. On high factors the product gives \(c\) exactly when all are \(c\), and otherwise \(T\). Two low positions kill a word. With one low position it is allowed only initially for \(1225,1248\) up to reversal, and anywhere for \(1245,1249\). Its value is \(b\), except that an initial \(d\) followed entirely by \(c\)'s gives \(d\). These rules follow by right multiplication. The map \(s(x)=x^2\) is a multiplicative retraction onto the high elements and zero, killing all low elements.

In \eqn{eq:block} take \(H=h(v_S^2)\), equal to \(T\) exactly on all-high assignments and zero elsewhere. Two original positions let us insert it. A shorter restriction is covered by validity and the bounded fragment. Next to \(H\) split a whole \(S\)-word using
\[
                    H+uv=H+s(u)v+us(v).
\]
On an all-high input \(H\) absorbs the duplicate, on one low factor only its unpowered copy can contribute, and on two low factors both sides vanish apart from \(H\). Choose a cut separating unpowered positions until at most one remains. Group the resulting terms by their unique possible simple low variable \(t\) in an allowed position. Terms with no such position disappear next to \(H\). On a low assignment at most one group is active. An original in \(D\) omitting \(t\) absorbs the entire active group. Otherwise the active occurrences of \(D\) and the block give either the constant \(b\), or \(d\) precisely when \(t=d\) and all their other letters are \(c\). Put
\[
                    J_t=h\left(t\prod_{x\in S\setminus\{t\}}x^2\right)
\]
with any fixed order and the orientation just chosen. It is \(T\) on all-high inputs, \(b\) on the \(t\)-low inputs and zero elsewhere. Two active positions, or one constant-\(b\) position, suffice to insert \(J_t\) beside \(H\). The assignment \(t=d\), others \(c\), distinguishes this case from zero active positions and from one exceptional position by the three values \(b,0,d\). Hence both sides permit exactly the same insertions. With \(J_t\) present remove the block's \(t\)-terms. Without it the exceptional position is either common in \(D\) or has full support on both sides and gives the same function next to \(H\). All insertions and replacements are bounded. This proves the four entries.

\subsection{A square on a chain}\label{sub:chain}
Twelve entries have \(E=\{0<q<a<T\}\), a single transient \(c\) with \(2c=h(c)\), \(h^{-1}(0)=\{0\}\), and \(A^2\subseteq E\). Up to reversal the positive part of the table in \(E\) is
\[
\begin{array}{c|ccc}
 \cdot&q&a&T\\\hline
 q&0&q&q\\ a&0&a&a\\ T&q&a&T
\end{array}
\]
The high product on \(\{a,T\}\) is minimum. A single \(q\) survives exactly when preceded only by \(T\)'s. Two \(q\)'s annihilate the word. Set \(F(x)=h(x)^2,\ J(x)=h(x)\). Then \(F\) is multiplicative, with commutative idempotent image, \(F(x)\le J(x)\), and
\begin{equation}\label{eq:twosplit} J(xy)=F(x)J(y)+J(x)F(y).\end{equation}
Distribute using this identity to get terms
\[
                   W=\prod_{x\in C}F(x)\ J(t)\prod_{x\in D}F(x)
\]
with one distinguished occurrence of \(t\). Either exterior block may be absent. To leave a prescribed occurrence unpowered, split successively at cuts separating it from another unpowered position and retain the summand that contains it unpowered. Other occurrences of the same variable remain squared. Alongside a word of length at least two we can therefore insert any of these summands, or its all-\(F\) projection, since that word already lies in \(E\).

Here \(TaqT=0\) and \(TqaT=q\), so we use a separate bound on rank. Consider an identity with at most \(L\) summands on either side, each a literal, a product of \(F\)-factors, or a displayed word with one distinguished occurrence. Keep each literal variable and each distinguished variable wherever it occurs. Group the remaining variables according to the \(F\)-blocks in which they occur, across both sides. There are at most \(4L\) blocks. Identify all members of each nonempty group, using commutativity and idempotence inside each block. This gives a valid identity in at most \(2L+2^{4L}\) variables. Conversely, substitute the product of the original group for its representative. Multiplicativity of \(F\) recovers every block containing that group. Thus Lemma~\ref{le:rank} and the laws of the \(F\)-image derive all such identities.

Fix one summand \(W\) of \(J(w)\) in a valid absorption \(P+J(w)=P\), with \(S=\supp(w)\). On inputs projected into \(\{a,T\}\), \(W\) is their minimum. Choose two original positions if available, retaining literal summands themselves and taking the all-\(F\) projection at other positions. On these inputs each chosen summand has projection at least \(W\). If their sum is idempotent, it is their join and absorbs \(W\). If the sum is transient, one input is \(c\) and the other is an idempotent \(e\) with \(c+e=c\). Since \(W\le e\), also \(c+W=c+e+W=c\). With just one original the desired absorption on these inputs follows from validity. The all-\(T\) assignment excludes an empty side.

Outside this case, \(W\ne0\) requires \(h(t)=q\), every variable of the first block \(C\) at projection \(T\), and all other positions high. Then \(W=q\). If \(t\) also occurs in an \(F\)-block, this case is impossible. Otherwise, choose the following additional witnesses.
\begin{enumerate}
\item With two original positions omitting \(t\), use both, taking the all-\(F\) projection at a nonliteral position. Their sum absorbs \(a\) by the preceding argument, hence absorbs \(q\). A single omitting nonliteral also suffices, since its all-\(F\) value is \(a\) or \(T\).
\item Suppose the sole omitting position is a literal \(y\). Retain it. The only possible value of \(y\) that fails to absorb \(q\) is the transient \(c\) with high projection. If this value is admissible, set \(y=c,\ t=q\), assign \(T\) to the remaining variables of \(C\), and \(a\) to all other high variables. Validity forces an original containing \(t\) to give \(q\), since all such originals give \(0\) or \(q\). Keep this literal \(t\), or the summand of this word distinguished at its single \(t\). Every letter before that \(t\) belongs to \(C\) or is \(y\) with \(h(c)=T\). The chosen summand gives \(q\) whenever \(y=c\) and \(W=q\). At other admissible values \(y\) itself absorbs \(q\).
\item If every original contains \(t\), assign \(T\) on \(C\), \(a\) on the other high variables, and \(t=c\) when \(h(c)=q\), taking \(t=q\) otherwise. A nonliteral that gives \(q\) contains a single \(t\) preceded only by letters of \(C\). Its summand distinguished there works throughout this case. If no nonliteral contributes, only literal copies of \(t\) can do so. When \(h(c)=q\), validity at \(t=c\) requires at least two copies, since \(c+q\ne c\). Their sum is \(q\) for both possible values \(c,q\). When \(h(c)\ne q\), one copy suffices.
\end{enumerate}
The high and low cases together use at most four witnesses. If the same literal position was chosen twice, retain it once. If a word supplied two different projections, both can be inserted beside it because they are idempotent. The sum of the retained witnesses absorbs \(W\) by the cases above. Its bounded-form identity follows from the rank bound, and the temporary projections may then be removed. Summing over the distinguished positions gives \(P+J(w)=P\). Lemma~\ref{le:phase} applies since \(A^2\subseteq E\).

\subsection{High products given by join or by a constant}
For the last fourteen entries use the names \(0,q,f,T\) in \(E\), with \(f<T\), \(q+f=f\) or \(T\), and \(q^2=0\). There is just one transient \(c\), \(2c=h(c)\), \(h^{-1}(0)=\{0\}\). The fibre over \(\{f,T\}\) is closed under both operations. High projected multiplication is join or the constant \(T\). A single \(q\) can survive everywhere, only initially, or only finally according to the table. A second \(q\) kills the product. Squaring on \(E\) is a multiplicative retraction, and \eqn{eq:twosplit} holds. For a nonliteral target \(w\) put \(M=F(w)\). It agrees with \(J(w)\) on all-high inputs and is zero elsewhere. In the constant case a nonliteral original is necessary (assign all letters \(f\)). With any second position it supplies the top on all-high inputs because all high pairs sum into \(E\). A sole original is a bounded premise. In the join case use the component construction of Section~\ref{sub:intersect} on high assignments with \(f\) as background and \(F(v)\) as auxiliary projection. The two shared-letter tests there are verified on the high subalgebra by the same flagged word closure. On a non-high assignment to the proposed concatenation its square projection is zero. The isolated-block and 300-block arguments are consequently valid for these insertions too. This gives \(M\) next to the original sum.

For a summand \(W\) of \eqn{eq:twosplit}, the remaining possible nonzero case is a unique simple \(t\) with \(h(t)=q\) in an allowed position, all other letters high. A nonliteral original containing one such \(t\) in an allowed position gives \(q\). Indeed, the low fibre is a singleton or, when \(h(c)=q\), every product of length at least two is additively idempotent. The literal \(t\) suffices if \(h(c)\ne q\), and two copies suffice otherwise. All other originals containing \(t\) give zero except a possible single literal \(t\). Consider the omitting originals.
\begin{enumerate}
\item If \(q+f=f\), two omitting positions always absorb \(q\). Their sum has high projection. If it stays transient, it fixes a high idempotent, hence absorbs \(q\). With fewer such positions keep them and the possible literal \(t\). They account for the whole actual sum in this case.
\item If \(q+f=T\) and the high product is join, put all other letters at \(f\) and let \(t=c\) when \(h(c)=q\), otherwise \(t=q\). In the absence of an earlier witness, validity forces a single literal \(t\) with \(h(c)=q\) and an omitting position. The latter gives \(f\) or \(T\). Either takes \(c\) to \(T\) under addition.
\item If \(q+f=T\) and the high product is constant, the tables have \(h(c)\ne q\). Giving all other letters \(f\) forces an omitting nonliteral original of projection \(T\). With a second omitting position its sum lies in \(E\) with projection \(T\). With none, the one original already absorbs \(q\) on the assignments in question.
\end{enumerate}
Thus \(M\) and at most two original positions absorb each \(W\). The projected block and \(M\) can each be written as \(h\) of a single word. Interior interchange holds for these fourteen tables, so Lemma~\ref{le:slots} applies. Add the summands, remove \(M\), and use Lemma~\ref{le:phase} with \(p=1,\ d\le2\).
\section{Exhaustion of the operation tables}\label{sec:exhaustion}

\subsection{Enumeration}
On \(0,1,2,3,4\) write each operation in row order. Under the 24 relabellings fixing zero take the lexicographically least pair (addition first). Sorting these pairs gives the indices \(1,\ldots,4717\).

Choose the ten sums \(i+j\), \(1\le i\le j\le4\). Fill in the other entries by symmetry and the zero law. Keep associative tables minimal under relabelling. For each, form the set \(\mathcal E\) of maps fixing zero and preserving the ten sums, by trying the \(5^4\) maps. Left multiplication \(L_i\) belongs to \(\mathcal E\), \(L_0=0\), and
\begin{equation}\label{eq:enum}
                  L_{i+j}=L_i+L_j,\qquad L_{L_i(j)}=L_i\circ L_j
\end{equation}
with pointwise addition. Assign \(L_i\in\mathcal E\) at the least unassigned index, propagate both requirements for assigned pairs, and discard inconsistent choices. Keep the least completed multiplication under automorphisms of the addition. Conversely \(ij=L_i(j)\) then has zero absorbing, both distributive laws by additivity and the first equality, and associativity by the second. This proves existence and uniqueness of a listed representative for each type. The 78 additions and their index ranges are given in Appendix~\ref{app:register}.

\subsection{Transfers}
For finite algebras \(A,B\) of one signature, choose generators \(b_1,\ldots,b_s\) of \(B\) (the whole carrier suffices). In \(A^{A^s}\times B\) close the pairs \((\mathrm{pr}_i,b_i)\) and the paired basic constants under the basic operations. Then \(B\in\Var(A)\) if and only if
\begin{equation}\label{eq:membership}
              (f,b),(f,b')\text{ both occur}\quad\Longrightarrow\quad b=b'.
\end{equation}
The first coordinates form the free \(s\)-generated term-function algebra of \(\Var(A)\). Under \eqref{eq:membership}, evaluation at the chosen generators induces a well-defined surjection to \(B\). Conversely, terms with the same first coordinate agree on \(A\) and hence on \(B\) if \(B\in\Var(A)\). For equality of varieties apply the test both ways. Coordinates can be discarded if the reduced set still has unique second coordinates, since restoring coordinates only separates more pairs. A family of quotient maps embeds a source into their product precisely when its kernels intersect in the diagonal. For four-element binary sources \(A_j\) use the binary test and \cite[Table~18]{Four}, then apply Lemma~\ref{le:zero}.

Word reversal transfers a basis to the opposite algebra. If nontrivial binary semirings \(B,C\) generate the same variety, their external-zero extensions \(B^0,C^0\) generate the same variety. Indeed, take a subalgebra of a nonempty power of \(B\) mapping onto \(C\). In the corresponding power of \(B^0\), adjoin the tuple of new zeros to the domain. This tuple is its additive identity and annihilates products. Extending the surjection by the new zero gives \(C^0\in\Var(B^0)\). Interchange \(B,C\) for the other inclusion.

For \(Z_{346},Z_{347}\) the nonzero part is closed, its binary sums all equal \(e=1\), and \(c=3\) satisfies \(c^2=c\ne e\). Write \(j(x)=2x\). For nonzero \(x,y\), distributivity gives \(ex=(y+y)x=e\) and \(xe=e\). Thus \(j\) maps onto the two-element lattice \(\{0,e\}\). Trahtman's theorem supplies a finite basis for the multiplicative semigroup of order five \cite{Trahtman}. Adjoin the homomorphism laws for \(j\), the lifted lattice laws, and the identities
\[
             x+y=x+y+j(x)j(y),\qquad x+j(x)=j(x).
\]
For \(J_S=\prod_{x\in S}j(x)\), the lattice laws give \(j(w)=J_{\supp(w)}\). If \(T\subseteq S=\supp(w)\) is nonempty, \(J_T\) absorbs \(J_S\), and \(J_S=j(w)\) absorbs \(w\).

In a valid equation \(P=Q\), assign \(c\) on \(U\) and zero elsewhere. Each surviving word gives \(c\). The three possible values \(0,c,e\) detect, respectively, zero, one, or at least two surviving occurrences. For each pair of positions on either side, let \(U\) be the union of their supports. The first displayed identity inserts \(J_U\) on that side. The opposite side has two occurrences supported in \(U\). They yield \(J_T\) for some \(T\subseteq U\), and \(J_T\) absorbs \(J_U\), so both sides may acquire \(J_U\). Keep all these common projections. They absorb any word whose support contains another occurrence. If a word of support \(S\) remains, it was the only occurrence supported in \(S\), and no proper subset of \(S\) supported any word. The test at \(c\) gives the same facts on the opposite side. Restrict the original equation to \(S\). Exactly one word survives on each side, giving a valid multiplicative identity. The multiplicative basis identifies these pairs, and the common projections may be removed.

\begin{ex}
For entries 1561 and 1030, both directions of the finite test can be kept small. To exhibit \(Z_{1030}\) as a quotient of a subalgebra of a power of \(Z_{1561}\), take target generators \(2,3,4\) and retain the source coordinates
\[
                         012,\quad102,\quad410,\quad120,\quad310 .
\]
Each string is one coordinate of the three generator tuples. Include the zero tuple and close under addition and multiplication. Pair each new vector with the result of the same operation on its target labels. There are 47 vectors and each has a unique label. Conversely, for target \(Z_{1561}\) take \(2,4\) as generators and use the coordinates
\[
                         01,\quad10,\quad30,\quad12,\quad02,\quad21,\quad31
\]
in \(Z_{1030}\). The same closure has 17 vectors, again with unique labels. The listed generators and zero generate the full target in both cases. Thus the two maps are surjective and \(\Var(Z_{1561})=\Var(Z_{1030})\).
\end{ex}

\subsection{The five unital exceptions}
The image under \(h\) is \(A_{1890}\) for entries \(1511,1916\) and \(A_{1892}\) for \(2771,3911\). Both images are NFB \cite[Table~18]{Four}, so Lemmas~\ref{le:maps} and~\ref{le:zero} apply.

For the fifth entry, \(Z_{1234}\), we give the argument of \cite[\S3]{Unital} in the language with zero. Its nonzero elements form \(A_{1465}\). Their sums are maxima in \(1<e<a<t\), except that \(1+1=e\) and \(a+a=t\). Multiplication is commutative, \(1\) is its unit, \(e^2=e\), \(a^2=ea=t\), and \(t\) absorbs every positive factor. For \(S=\supp(w)\),
\begin{equation}\label{eq:unitabs}
 P+w=P\quad\Longleftrightarrow\quad
 \#(P|_S)\ge2\quad\text{and}\quad
 \sum_{v\text{ in }P|_S}|v|_x\ge2\quad(x\in S).
\end{equation}
Give the letters of \(S\) value \(1\) and the others zero. Adding \(w\) changes a sum of fewer than two surviving occurrences. Now change one \(x\in S\) to \(a\). With no occurrence of \(x\) the restricted sum is scalar, with one it is \(a\), and neither absorbs \(w\in\{a,t\}\). Conversely, if a letter of \(S\) is zero, \(w=0\). On scalar inputs in \(S\), two surviving terms already sum to \(e\). A letter assigned \(t\) supplies a summand \(t\). Two occurrences of a letter assigned \(a\) give \(t\) within one word or two high summands whose sum is \(t\). These facts prove sufficiency, with multiplicities counted throughout.

For an undirected \(n\)-cycle (\(n\ge5\)), let \(P_D\) be the edge sum of \(D\), any subset of its edges. In the full cycle every vertex has degree two, so \(P_n+w_n=P_n\) by \eqref{eq:unitabs}. Suppose \(Q=P_D\). Giving a new letter \(t\) and all others \(1\) excludes new letters. Giving \(1\) to a singleton and zero elsewhere excludes singleton supports. On each edge of \(D\), the two endpoints at \(1\) recover exactly one occurrence. Giving either endpoint \(a\) forces its exponent to be one, so commutativity gives \(Q=P_D+V\). The additive order defined by \(u+s=v\) for some \(s\) is the chain \(0<1<e<a<t\). Thus \(P_D\le P_D+v\le P_D+V=P_D\) for each extra occurrence \(v\). By \eqref{eq:unitabs}, both edges incident with every vertex of \(\supp(v)\) lie in \(D\) and have both ends in \(\supp(v)\). Following the cycle forces full support and all edges in \(D\).

At the first expanded step introducing a full-support word, the altered old terms consequently form the whole cycle. No letter belongs to every edge, so the exterior factors are absent. As in Theorem~\ref{th:cycle}, specialize away variables with empty images. The assignment \(t,1,\ldots,1\) forces equality of the source variable sets. In the resulting change \(\sigma(U)\to\sigma(V)\), fix the choices at all but one position of an old word. Every expansion has degree two, so each source image is homogeneous of degree one or two. A variable of degree two occurs only as a literal, once, since otherwise an edge is duplicated. A degree-one variable is paired with a different variable, since repeating it allows a square on expansion. Its choices belong to the two neighbours of any fixed choice for its partner. Each unordered source pair occurs once, by the same no-duplication argument.

The supports of \(U\) are therefore incomparable singletons and pairs. Restricting to their proper subsets rules out any new proper-subset word. On each support the tests at \(1\) and then at \(a\) recover the single monomial of \(U\), with each exponent one, in \(V\). By the additive order \(U\) absorbs each extra word separately. A degree-two variable occurs only once in \(U\), so \eqref{eq:unitabs} excludes it from every extra word. All remaining variables supply at most two vertices each. Recovered monomials expand only to edges, and an extra word on at most \(k\) variables can reach at most \(2k\) vertices. Taking \(n>2k\) rules out the first change and proves nonfinite basability.

\subsection{Sources of the remaining entries}
The \textsf{I} entries follow the numbering of \cite[\S22 and Appendices~A, C]{FiveAI}. For \textsf{U}, label the zero and unit \(0,1\), and take the least table pair over permutations of the other three labels, as in \cite[Appendix~B]{Unital}. Its five nonidempotent NFB entries are \(170,173,257,260,261\). Lemma~\ref{le:zero} applies to their binary reducts.

Three further criteria apply in the binary language. Every subvariety of the variety of multiplicatively idempotent semirings is finitely based \cite[Theorem~1.1]{MI}. For the variety generated by the two-element semirings, the membership identities and the hereditary finite-basis theorem are given in \cite[Theorem~3.1]{Four}. For \(n\ge2\) put \(m=2^n-2\). The three identities
\[
                  x^n=x,\qquad (m+1)x=x,\qquad mx^2=mx
\]
define the ambient Mal'cev product relative to the semiring axioms by \cite[Corollary~2.6]{Malcev}. Every subvariety of this product is finitely based by \cite[Theorem~4.5]{Malcev}. These implications justify respectively the entries \textsf{B}, \textsf{V} and \textsf{M}. For finite rings, Kruse proves finite basability in the ring language \cite{Kruse}. At additive exponent \(a\ge2\), the binary terms \(ax\) and \((a-1)x\) define zero and the inverse of \(x\), respectively. The resulting transfer of a ring basis to the binary language is proved in \cite[Proposition~2.7]{Four}. The one-element case is immediate.

Among the 917 five-element references of types \(\mathsf E,\mathsf P,\mathsf O,\mathsf Z\), 801 point directly to one of the other 3,800 entries. Each of the remaining 116 points to one of the 801. Thus the references can be evaluated in two passes.

\begin{proof}[Proof of Theorem~\ref{th:main}]
Equation~\eqref{eq:enum} gives one row per isomorphism type. Each positive row invokes the criterion specified in Appendix~\ref{app:register}. The arguments in Sections~\ref{sec:tools} and~\ref{sec:fibres}--\ref{sec:zero-layers} apply on arbitrary variable sets. The transfers use \eqref{eq:membership} in both directions, reversal, or the external-zero construction. Among the 2,719 nonidempotent nonunital entries, ten have an NFB term retract, thirteen generate the same variety as a listed NFB source, and two satisfy Theorem~\ref{th:cycle}. Their indices and sources are in Appendix~\ref{app:negative}. This gives \(2719-10-13-2=2694\) positive entries in that class. The other three classes contribute \(31+73+5=109\) negative entries. The totals are \(109+25=134\) and \(4717-134=4583\). Lemma~\ref{le:zero} gives both signatures.
\end{proof}

\begin{cor}\label{co:images}
For a five-element semiring \(A\) with zero and nonidempotent addition, \(A\) is NFB precisely when \(60A\cong A_{1890}\) or \(A_{1892}\), or \(A\cong Z_{1230},Z_{1233},Z_{1234}\). These last three are exactly the NFB types of order five with zero whose additive idempotents form an FB semiring.
\end{cor}
\begin{proof}
Restrict both tables to the fixed points of \(h(x)=60x\), equivalently to the \(i\) with \(i+i=i\). For the 30 nonidempotent negative entries in Appendix~\ref{app:negative}, the four-element restrictions split as follows.
\begin{center}\small
\begin{tabular}{@{}l l@{}}\toprule
Image & Indices of the five-element semirings\\\midrule
\(A_{1890}\) & 63, 650, 661, 1039, 1045, 1510, 1511, 1519, 1915, 1916, 1923, 4285, 4286\\
\(A_{1892}\) & 116, 750, 768, 1107, 1278, 2287, 2423, 2770, 2771, 3910, 3911, 4050, 4383, 4384\\
\bottomrule\end{tabular}
\end{center}
To identify the images, minimize the restricted table pair over all \(4!\) labellings. In both rows the multiplication string is \texttt{0003001301233333}. The addition strings are \texttt{0000010100220123} and \texttt{0000011101220123}, respectively, as in \cite[Table~18]{Four} up to relabelling. Both images are NFB, so Lemma~\ref{le:maps} also gives the converse implication for any entry with either image. In the three remaining entries the image is the chain \(0<3<1\), with addition given by maximum and multiplication given by maximum on \(\{3,1\}\), zero absorbing. Its multiplication is idempotent, so it is FB by \cite[Theorem~1.1]{MI}. Theorem~\ref{th:cycle} and the unital argument above give the three NFB algebras themselves. For idempotent addition \(60A=A\), completing the count.
\end{proof}

\begin{cor}\label{co:extensions}
Of the 2,341 four-element binary semirings \(S\), exactly 65 change basis status on adjoining a new zero as additive identity and multiplicative zero. In all 65 cases \(S\) is FB and \(S^0\) is NFB.
\end{cor}
\begin{proof}
The new zero is determined by the operations. Deleting it recovers \(S\), and every \(Z_i\) with nonzero part closed under both operations arises uniquely this way. For each of the 134 starred indices, discard its row and column zero in each table. Retain it precisely when neither restricted table contains zero. Relabel the four remaining elements in all 24 orders and compare the least pair with \cite[Table~18]{Four}. The respective counts of FB and NFB restrictions, with rows indexed by the addition and unit of \(S^0\), are
\[
\begin{array}{lrr}
\toprule & S\text{ FB} & S\text{ NFB}\\\midrule
\text{idempotent, unital}&9&18\\
\text{idempotent, nonunital}&40&27\\
\text{nonidempotent, unital}&3&2\\
\text{nonidempotent, nonunital}&13&10\\\midrule
\text{total}&65&57\\\bottomrule
\end{array}
\]
This accounts for every NFB source in the four-element classification, which has 57 such sources and 2,284 FB sources. The other \(2284-65=2219\) FB sources therefore have FB extensions. The nonzero parts of \(Z_{1230},Z_{1233},Z_{1234}\) are \(A_{822},A_{1450},A_{1465}\), respectively. Related zero extensions with idempotent addition are studied in \cite{ZW}, and an NFB six-element semiring with an FB seven-element extension is given in \cite{Ding}.
\end{proof}

\smallskip\noindent\textit{Use of AI tools.}
An AI assistant was used in writing and typesetting the article and in preparing and checking the operation tables. The author takes responsibility for the article.

\appendix
\section{The nonfinitely based types}\label{app:negative}
Indices refer to the canonical table pairs in Section~\ref{sec:exhaustion}. A unit is two-sided.
\begin{center}\small
\begin{tabular}{@{}>{\raggedright\arraybackslash}p{.24\linewidth}p{.70\linewidth}@{}}\toprule
Class & Catalogue indices\\ \midrule
Idempotent, unital (31) & \hyperlink{z-1444}{1444}, \hyperlink{z-1445}{1445}, \hyperlink{z-1475}{1475}, \hyperlink{z-1476}{1476}, \hyperlink{z-1630}{1630}, \hyperlink{z-1632}{1632}, \hyperlink{z-1633}{1633}, \hyperlink{z-1641}{1641}, \hyperlink{z-1646}{1646}, \hyperlink{z-1649}{1649}, \hyperlink{z-1686}{1686}, \hyperlink{z-1695}{1695}, \hyperlink{z-1769}{1769}, \hyperlink{z-1834}{1834}, \hyperlink{z-1846}{1846}, \hyperlink{z-2019}{2019}, \hyperlink{z-2021}{2021}, \hyperlink{z-2049}{2049}, \hyperlink{z-2050}{2050}, \hyperlink{z-2570}{2570}, \hyperlink{z-2579}{2579}, \hyperlink{z-2995}{2995}, \hyperlink{z-2997}{2997}, \hyperlink{z-2999}{2999}, \hyperlink{z-3000}{3000}, \hyperlink{z-3009}{3009}, \hyperlink{z-3014}{3014}, \hyperlink{z-3017}{3017}, \hyperlink{z-3025}{3025}, \hyperlink{z-3119}{3119}, \hyperlink{z-3120}{3120}.\\[3pt]
Idempotent, nonunital (73) & \hyperlink{z-1427}{1427}, \hyperlink{z-1428}{1428}, \hyperlink{z-1430}{1430}, \hyperlink{z-1432}{1432}, \hyperlink{z-1443}{1443}, \hyperlink{z-1447}{1447}, \hyperlink{z-1448}{1448}, \hyperlink{z-1450}{1450}, \hyperlink{z-1474}{1474}, \hyperlink{z-1601}{1601}, \hyperlink{z-1602}{1602}, \hyperlink{z-1603}{1603}, \hyperlink{z-1624}{1624}, \hyperlink{z-1625}{1625}, \hyperlink{z-1626}{1626}, \hyperlink{z-1628}{1628}, \hyperlink{z-1629}{1629}, \hyperlink{z-1636}{1636}, \hyperlink{z-1637}{1637}, \hyperlink{z-1645}{1645}, \hyperlink{z-1647}{1647}, \hyperlink{z-1648}{1648}, \hyperlink{z-1650}{1650}, \hyperlink{z-1658}{1658}, \hyperlink{z-1676}{1676}, \hyperlink{z-1678}{1678}, \hyperlink{z-1680}{1680}, \hyperlink{z-1681}{1681}, \hyperlink{z-1684}{1684}, \hyperlink{z-1685}{1685}, \hyperlink{z-1687}{1687}, \hyperlink{z-1689}{1689}, \hyperlink{z-1690}{1690}, \hyperlink{z-1708}{1708}, \hyperlink{z-1822}{1822}, \hyperlink{z-1979}{1979}, \hyperlink{z-1980}{1980}, \hyperlink{z-1999}{1999}, \hyperlink{z-2000}{2000}, \hyperlink{z-2001}{2001}, \hyperlink{z-2018}{2018}, \hyperlink{z-2048}{2048}, \hyperlink{z-2561}{2561}, \hyperlink{z-2566}{2566}, \hyperlink{z-2567}{2567}, \hyperlink{z-2569}{2569}, \hyperlink{z-2571}{2571}, \hyperlink{z-2598}{2598}, \hyperlink{z-2638}{2638}, \hyperlink{z-2650}{2650}, \hyperlink{z-2723}{2723}, \hyperlink{z-2929}{2929}, \hyperlink{z-2930}{2930}, \hyperlink{z-2967}{2967}, \hyperlink{z-2968}{2968}, \hyperlink{z-2973}{2973}, \hyperlink{z-2990}{2990}, \hyperlink{z-2991}{2991}, \hyperlink{z-2993}{2993}, \hyperlink{z-2994}{2994}, \hyperlink{z-2996}{2996}, \hyperlink{z-2998}{2998}, \hyperlink{z-3003}{3003}, \hyperlink{z-3004}{3004}, \hyperlink{z-3013}{3013}, \hyperlink{z-3015}{3015}, \hyperlink{z-3016}{3016}, \hyperlink{z-3018}{3018}, \hyperlink{z-3080}{3080}, \hyperlink{z-3118}{3118}, \hyperlink{z-3336}{3336}, \hyperlink{z-3354}{3354}, \hyperlink{z-3752}{3752}.\\[3pt]
Nonidempotent, unital (5) & \hyperlink{z-1234}{1234}, \hyperlink{z-1511}{1511}, \hyperlink{z-1916}{1916}, \hyperlink{z-2771}{2771}, \hyperlink{z-3911}{3911}.\\[3pt]
Nonidempotent, nonunital (25) & \hyperlink{z-63}{63}, \hyperlink{z-116}{116}, \hyperlink{z-650}{650}, \hyperlink{z-661}{661}, \hyperlink{z-750}{750}, \hyperlink{z-768}{768}, \hyperlink{z-1039}{1039}, \hyperlink{z-1045}{1045}, \hyperlink{z-1107}{1107}, \hyperlink{z-1230}{1230}, \hyperlink{z-1233}{1233}, \hyperlink{z-1278}{1278}, \hyperlink{z-1510}{1510}, \hyperlink{z-1519}{1519}, \hyperlink{z-1915}{1915}, \hyperlink{z-1923}{1923}, \hyperlink{z-2287}{2287}, \hyperlink{z-2423}{2423}, \hyperlink{z-2770}{2770}, \hyperlink{z-3910}{3910}, \hyperlink{z-4050}{4050}, \hyperlink{z-4285}{4285}, \hyperlink{z-4286}{4286}, \hyperlink{z-4383}{4383}, \hyperlink{z-4384}{4384}.\\[3pt]
\bottomrule\end{tabular}\end{center}
For the 25 nonidempotent nonunital entries the first two rows below give the images of the term retraction \(2x\). A variety in the left column is generated by every entry to its right.
\begin{center}\small\begin{tabular}{@{}ll@{}}\toprule Source or argument & Entries\\ \midrule
Image \(A_{1890}\) & \hyperlink{z-63}{63}, \hyperlink{z-650}{650}, \hyperlink{z-1039}{1039}, \hyperlink{z-1045}{1045}, \hyperlink{z-1923}{1923}\\
Image \(A_{1892}\) & \hyperlink{z-116}{116}, \hyperlink{z-750}{750}, \hyperlink{z-1107}{1107}, \hyperlink{z-1278}{1278}, \hyperlink{z-4050}{4050}\\
\(\Var(Z_{1107})\) & \hyperlink{z-2423}{2423}\\
\(\Var(Z_{116})\) & \hyperlink{z-3910}{3910}, \hyperlink{z-4383}{4383}\\
\(\Var(Z_{1511})\) & \hyperlink{z-661}{661}\\
\(\Var(Z_{1916})\) & \hyperlink{z-4286}{4286}\\
\(\Var(Z_{2771})\) & \hyperlink{z-768}{768}\\
\(\Var(Z_{3911})\) & \hyperlink{z-4384}{4384}\\
\(\Var(Z_{63})\) & \hyperlink{z-1915}{1915}, \hyperlink{z-4285}{4285}\\
\(\Var(Z_{650})\) & \hyperlink{z-1510}{1510}, \hyperlink{z-1519}{1519}\\
\(\Var(Z_{750})\) & \hyperlink{z-2287}{2287}, \hyperlink{z-2770}{2770}\\
Theorem~\ref{th:cycle} & \hyperlink{z-1230}{1230}, \hyperlink{z-1233}{1233}\\
\bottomrule\end{tabular}\end{center}
\clearpage
\section{Operation tables and basis criteria}\label{app:register}

The table of additive monoids gives the ten sums \(i+j\), \(1\le i\le j\le4\), in row order. In the product register each of the four rows on labels \(1,\ldots,4\) has a two-character code in the key on page~\pageref{tab:productrows}. Read four such codes in order to recover \(ij\) for every nonzero \(i,j\). The omitted sums and products are fixed by symmetry of addition and the zero laws. For example, \(Z_{1230}\) has product string \texttt{1G1G2230}. Its four row codes give \texttt{1111}, \texttt{1111}, \texttt{1133}, \texttt{1234}, which is \eqref{eq:cycleprod}. Each asterisk marks an NFB type.

\subsection*{Key to the proof column}
An integer after an equality or opposite code refers to \(Z_i\). A source named \(A_i\) is the four-element binary algebra of \cite[Table~18]{Four}. The \(K_i\) below have order at most three. Threshold codes give margin and depth \(md\), followed, when splitting is needed, by arity and exponent \(kr\). For example, \textsf{T2222} means \(m=d=k=r=2\). For \textsf{W} the letters c/f denote chain/flat order, p/s the two-input or one-transient lift, and r reversal. For \textsf{X} the numbers 1 through 6 are, in order, the two cases \(1114,1206\), the case \(1112\), and the three head families in the subsection following Section~\ref{sub:positive}. The suffix r again denotes reversal.
\begingroup\footnotesize\setlength{\tabcolsep}{3pt}\renewcommand{\arraystretch}{.95}
\begin{longtable}{@{}l p{.72\linewidth} rr@{}}\toprule Code & Criterion or source & FB & NFB\\\midrule\endfirsthead
\toprule Code & Criterion or source (continued) & FB & NFB\\\midrule\endhead
\bottomrule\endfoot
\textsf{I} & Five-element idempotent-addition source \cite{FiveAI}, indexed there. & 1748 & 104\\
\textsf{U} & Five-element unital source \cite{Unital}, index in its order-five table. & 141 & 5\\
\textsf{E} & Equal binary variety, source follows the letter. Use \eqn{eq:membership} both ways. & 880 & 13\\
\textsf{P} & Equal variety by two subpower quotients, source follows. & 31 & 0\\
\textsf{O} & Opposite multiplication of the indicated entry. & 48 & 0\\
\textsf{Z} & External-zero extension of equivalent nonzero parts. The other extension follows. & 5 & 0\\
\textsf{R} & The retraction \(2x\) has the indicated four-element NFB image. & 0 & 10\\
\textsf{N} & Nilpotent multiplication of the indicated index. & 187 & 0\\
\end{longtable}\endgroup
\clearpage
\subsection*{Sources for external zeros and retractions}
\begin{center}\small\begin{tabular}{@{}rrrr@{}}\toprule Entry & Other extension & First nonzero part & Second nonzero part\\\midrule
1909 & 4278 & \(A_{746}\) & \(A_{631}\)\\
2383 & 1561 & \(A_{197}\) & \(A_{205}\)\\
3904 & 4376 & \(A_{765}\) & \(A_{635}\)\\
3985 & 4398 & \(A_{770}\) & \(A_{1606}\)\\
4052 & 1909 & \(A_{1232}\) & \(A_{746}\)\\
\bottomrule\end{tabular}\end{center}
\noindent The two images in Lemma~\ref{le:maps} for each \textsf{D} entry are given below in the order of its two terms in the key. The four-element sources use the numbering of \cite[Table~18]{Four}.
\begin{center}\footnotesize\setlength{\tabcolsep}{3pt}\begin{tabular}{@{}rll@{\quad}rll@{\quad}rll@{\quad}rll@{}}\toprule
Index & \(p(A)\) & \(q(A)\) & Index & \(p(A)\) & \(q(A)\) & Index & \(p(A)\) & \(q(A)\) & Index & \(p(A)\) & \(q(A)\)\\\midrule
204 & A2263 & A732 & 230 & K137 & A416 & 235 & A2123 & A732 & 238 & A2148 & A805\\
241 & K137 & A280 & 244 & A2192 & A777 & 247 & K137 & A441 & 280 & A1836 & K122\\
4041 & A2263 & A1911 & 4073 & A2263 & A1001 & 4322 & K137 & A1330 & 4334 & K137 & A387\\
4340 & K137 & A1348 & 4354 & K137 & A1338 & 4366 & A2123 & A1911 & 4368 & A2148 & A813\\
4370 & A2148 & A1927 & 4406 & A2148 & A1292 & 4416 & A2123 & A1001 & 4424 & A2148 & A1017\\
4426 & A2148 & A1959 & 4432 & A2192 & A785 & 4434 & A2192 & A1919 & 4438 & K137 & A1389\\
4446 & K137 & A395 & 4452 & K137 & A1356 & 4454 & K137 & A1395 & 4464 & A2192 & A1013\\
4468 & A2192 & A1954 & 4472 & K137 & A473 & 4474 & K137 & A1365 & 4498 & K137 & A1369\\
4504 & A2192 & A1723 & 4506 & K137 & A1399 & 4535 & K137 & A1334 & 4540 & A2123 & A1784\\
4541 & A2263 & A1217 & 4544 & A2148 & A1279 & 4547 & K137 & A391 & 4550 & A2192 & A1710\\
4553 & K137 & A1352 & 4568 & K137 & A165 & 4667 & A1836 & K108 & 4675 & A1836 & K106\\
\bottomrule\end{tabular}\end{center}
\subsection*{The additive monoids}
Each range has the indicated addition. Within it the original multiplication tables are ordered lexicographically.
\begingroup\footnotesize\setlength{\tabcolsep}{4pt}
\begin{longtable}{@{}rl@{\hspace{1.6em}}rl@{\hspace{1.6em}}rl@{}}\toprule Range & Addition & Range & Addition & Range & Addition\\\midrule\endfirsthead
\toprule Range & Addition & Range & Addition & Range & Addition\\\midrule\endhead\bottomrule\endfoot
1--13 & \texttt{0234222222} & 14--17 & \texttt{0234222223} & 18--35 & \texttt{0234222224}\\
36--52 & \texttt{0234222234} & 53--80 & \texttt{0234222324} & 81--97 & \texttt{0234222333}\\
98--198 & \texttt{0234222334} & 199--212 & \texttt{0234222343} & 213--224 & \texttt{0234224242}\\
225--266 & \texttt{0234224342} & 267--277 & \texttt{0234233222} & 278--280 & \texttt{0234234423}\\
281--282 & \texttt{0243222010} & 283--284 & \texttt{0243222101} & 285--287 & \texttt{0243222222}\\
288--299 & \texttt{0243222343} & 300--390 & \texttt{1111111111} & 391--422 & \texttt{1111111112}\\
423--500 & \texttt{1111111114} & 501--525 & \texttt{1111111121} & 526--550 & \texttt{1111111122}\\
551--555 & \texttt{1111111123} & 556--587 & \texttt{1111111134} & 588--599 & \texttt{1111111212}\\
\end{longtable}\endgroup
\clearpage
\subsection*{Auxiliary algebras of order at most three}
Here \emph{both} strings are the full row tables, including any zeros. Labels in these binary source tables need not place the additive identity first. All are FB. A numerical source denotes a five-element entry, \textsf{Ri} a finite ring, and \textsf{Tr} the trivial algebra.

\begingroup\fontsize{8.3}{11}\selectfont\setlength{\tabcolsep}{1.4pt}
\noindent\begin{tabular*}{\linewidth}{@{\extracolsep{\fill}}rlll@{\hspace{1em}\extracolsep{\fill}}rlll@{\hspace{1em}\extracolsep{\fill}}rlll@{}}\toprule
\(K\) & Addition & Product & Proof & \(K\) & Addition & Product & Proof & \(K\) & Addition & Product & Proof\\\midrule
1 & \texttt{0} & \texttt{0} & \textsf{Tr} & 2 & \texttt{0000} & \texttt{0000} & \textsf{V} & 3 & \texttt{0000} & \texttt{0001} & \textsf{B}\\
4 & \texttt{0001} & \texttt{0000} & \textsf{V} & 5 & \texttt{0001} & \texttt{0001} & \textsf{B} & 6 & \texttt{0001} & \texttt{0011} & \textsf{B}\\
7 & \texttt{0001} & \texttt{0101} & \textsf{B} & 8 & \texttt{0001} & \texttt{0111} & \textsf{B} & 9 & \texttt{0001} & \texttt{1111} & \textsf{N2}\\
10 & \texttt{0110} & \texttt{0000} & \textsf{N2} & 11 & \texttt{0110} & \texttt{0001} & \textsf{Ri} & 12 & \texttt{000000000} & \texttt{000000000} & \textsf{V}\\
13 & \texttt{000000000} & \texttt{000000001} & \textsf{EA212} & 14 & \texttt{000000000} & \texttt{000000002} & \textsf{V} & 15 & \texttt{000000000} & \texttt{000000012} & \textsf{EA274}\\
16 & \texttt{000000000} & \texttt{000001002} & \textsf{EA410} & 17 & \texttt{000000000} & \texttt{000001012} & \textsf{EA434} & 18 & \texttt{000000000} & \texttt{000010002} & \textsf{B}\\
19 & \texttt{000000000} & \texttt{000011011} & \textsf{V} & 20 & \texttt{000000000} & \texttt{000011012} & \textsf{B} & 21 & \texttt{000000000} & \texttt{000011022} & \textsf{B}\\
\bottomrule\end{tabular*}\par\endgroup
\clearpage
\phantomsection\label{tab:productrows}
\subsection*{Multiplication row codes}
The 155 rows below list products with \(1,2,3,4\) in that order.
\begin{center}\small
\begin{tabular*}{.96\linewidth}{@{\extracolsep{\fill}}ll ll ll ll ll@{}}\toprule
Code & Row & Code & Row & Code & Row & Code & Row & Code & Row\\\midrule
\texttt{00} & \texttt{0000} & \texttt{01} & \texttt{0001} & \texttt{02} & \texttt{0011} & \texttt{03} & \texttt{0200} & \texttt{04} & \texttt{0202}\\
\texttt{05} & \texttt{0204} & \texttt{06} & \texttt{0220} & \texttt{07} & \texttt{0222} & \texttt{08} & \texttt{0223} & \texttt{09} & \texttt{0224}\\
\texttt{0A} & \texttt{0230} & \texttt{0B} & \texttt{0232} & \texttt{0C} & \texttt{0233} & \texttt{0D} & \texttt{0234} & \texttt{0E} & \texttt{0243}\\
\texttt{0F} & \texttt{0244} & \texttt{0G} & \texttt{0300} & \texttt{0H} & \texttt{0301} & \texttt{0J} & \texttt{0303} & \texttt{0K} & \texttt{0330}\\
\texttt{0L} & \texttt{0333} & \texttt{0M} & \texttt{0334} & \texttt{0N} & \texttt{0340} & \texttt{0P} & \texttt{0344} & \texttt{0R} & \texttt{0400}\\
\texttt{10} & \texttt{0404} & \texttt{11} & \texttt{0440} & \texttt{12} & \texttt{0444} & \texttt{13} & \texttt{1000} & \texttt{14} & \texttt{1001}\\
\texttt{15} & \texttt{1004} & \texttt{16} & \texttt{1010} & \texttt{17} & \texttt{1011} & \texttt{18} & \texttt{1014} & \texttt{19} & \texttt{1033}\\
\bottomrule\end{tabular*}\end{center}
Each register line starts with the index \(i\). Its five pairs give the products and proof codes for \(i,i+1,\ldots,i+4\), from left to right. The final line ends at 4,717. A numerical \textsf{E}, \textsf{P}, \textsf{O} or \textsf{Z} link leads to the cited five-element entry.
\newcommand{\zentry}[5]{\hypertarget{z-#1}{\texttt{#2}} & \if\relax\detokenize{#5}\relax\textsf{#3}\else\hyperlink{z-#5}{\textsf{#3}}\fi\if\relax\detokenize{#4}\relax\else\textsuperscript{#4}\fi}
\newcommand{\zhead}[1]{\multicolumn{2}{c}{\(Z_{#1}\)}}
\newcommand{\zcols}{\toprule \(i\) & \zhead{i} & \zhead{i+1} & \zhead{i+2} & \zhead{i+3} & \zhead{i+4}\\\midrule}
\subsection*{Products and proofs by index}
\begingroup\fontsize{9}{11.4}\selectfont\setlength{\tabcolsep}{1.3pt}\setlength{\LTleft}{0pt plus 1fill}\setlength{\LTright}{0pt plus 1fill}
\begin{longtable}{@{}r@{\hspace{.38em}}l@{\hspace{.19em}}l@{\hspace{.38em}}l@{\hspace{.19em}}l@{\hspace{.38em}}l@{\hspace{.19em}}l@{\hspace{.38em}}l@{\hspace{.19em}}l@{\hspace{.38em}}l@{\hspace{.19em}}l@{}}
\zcols\endfirsthead
\zcols\endhead
\bottomrule\endfoot
\pdfbookmark[2]{Entries 1 to 250}{entries-1}1 & \zentry{1}{00000000}{N2}{}{} & \zentry{2}{00070707}{E4171}{}{4171} & \zentry{3}{00070708}{E4173}{}{4173} & \zentry{4}{00070709}{E4175}{}{4175} & \zentry{5}{0007070D}{E4177}{}{4177}\\
6 & \zentry{6}{00070809}{E4179}{}{4179} & \zentry{7}{0007080D}{E4181}{}{4181} & \zentry{8}{00070B09}{E4}{}{4} & \zentry{9}{00070C0C}{E4}{}{4} & \zentry{10}{00070C0D}{E4}{}{4}\\
11 & \zentry{11}{00070C0F}{E4189}{}{4189} & \zentry{12}{00070D0D}{E4191}{}{4191} & \zentry{13}{00070D0E}{E4193}{}{4193} & \zentry{14}{00000000}{N2}{}{} & \zentry{15}{00070707}{E4196}{}{4196}\\
16 & \zentry{16}{00070708}{E4198}{}{4198} & \zentry{17}{0007080D}{E4200}{}{4200} & \zentry{18}{00000000}{N2}{}{} & \zentry{19}{00060600}{S22}{}{} & \zentry{20}{00060611}{T22}{}{}\\
21 & \zentry{21}{00070707}{T22}{}{} & \zentry{22}{00070709}{T22}{}{} & \zentry{23}{00070712}{T22}{}{} & \zentry{24}{00070B07}{W1cp}{}{} & \zentry{25}{00070B09}{Y22}{}{}\\
26 & \zentry{26}{00070B12}{E88}{}{88} & \zentry{27}{00090900}{T22}{}{} & \zentry{28}{00090909}{T22}{}{} & \zentry{29}{00090911}{T2222}{}{} & \zentry{30}{00090912}{E2}{}{2}\\
31 & \zentry{31}{00090D09}{E91}{}{91} & \zentry{32}{00090D11}{Y2222}{}{} & \zentry{33}{00090D12}{E4}{}{4} & \zentry{34}{00111100}{N3}{}{} & \zentry{35}{00121212}{S22}{}{}\\
36 & \zentry{36}{00000000}{N2}{}{} & \zentry{37}{00060600}{S22}{}{} & \zentry{38}{00060611}{T22}{}{} & \zentry{39}{00060A00}{S22}{}{} & \zentry{40}{00060A11}{Y22}{}{}\\
\end{longtable}\endgroup
\end{document}